\documentclass[12pt,a4paper]{amsart}
\usepackage{amsmath,amssymb,amsthm}
\usepackage[shortlabels]{enumitem}
\usepackage[colorlinks=true,linkcolor=blue,citecolor=blue,urlcolor=blue]{hyperref}

\newtheorem{theorem}{Theorem}[section]
\newtheorem{proposition}[theorem]{Proposition}
\newtheorem{lemma}[theorem]{Lemma}
\newtheorem{corollary}[theorem]{Corollary}
\theoremstyle{definition}

\theoremstyle{remark}
\newtheorem{remark}[theorem]{Remark}

\numberwithin{equation}{section}
\newcommand{\R}{\mathbb{R}}
\newcommand{\Sph}{\mathbb{S}}
\newcommand{\D}{\mathbb{D}}
\newcommand{\So}{\Sigma_0}
\newcommand{\Hb}{\overline{H}{}^1}
\newcommand{\Fix}{\operatorname{Fix}}
\newcommand{\Conf}{\operatorname{Conf}}
\newcommand{\Isom}{\operatorname{Isom}}
\newcommand{\dv}{\operatorname{div}}
\newcommand{\dA}{\,dA}
\newcommand{\ds}{\,ds}

\begin{document}

\title[Gaussian and geodesic curvatures on the disk under symmetry]{Prescribing Gaussian and geodesic curvatures on the disk under a compact group of symmetries}
\author{Rafael L\'opez}
\address{Department of Geometry and Topology. University of Granada. 18071 Granada, Spain}
\email{rcamino@ugr.es}


\begin{abstract}
We prescribe, by a conformal change of metric, the Gaussian curvature $K$ of a disk
and the geodesic curvature $h$ of its boundary, when $K$ and $h$ are invariant under
a compact group of conformal transformations without common fixed points on the
boundary. We prove that a solution exists if $K$ is positive somewhere and the
positive part of $h$ is small in terms of $K$ and of a bound for $|h|$, with no
restriction on the negative part of $K$. We extend this result to surfaces with
conical singularities and corners. For radial $K$, positive at the centre and
changing sign once, we prove that every constant geodesic curvature, except possibly
one, can be prescribed.
\end{abstract}

\maketitle

%=================================================================
\section{Introduction}\label{sec:intro}
%=================================================================

Let $(\Sigma,\tilde g)$ be a compact connected surface with non-empty smooth boundary $\partial\Sigma$. Given smooth functions $K\colon\Sigma\to\R$ and $h\colon\partial\Sigma\to\R$, we ask whether there is a metric $g=e^{u}\tilde g$ conformal to $\tilde g$ whose Gaussian curvature is $K$ and for which the geodesic curvature of $\partial\Sigma$ is $h$. Denoting by $K_{\tilde g}$, $h_{\tilde g}$ the curvatures of $\tilde g$, by $\Delta$ the Laplace--Beltrami operator of $\tilde g$ and by $\nu$ the outward unit normal, this amounts to solving
\begin{equation}\label{eq:main}
\begin{cases}
-\Delta u+2K_{\tilde g}=2Ke^{u} & \text{in }\Sigma,\\[2pt]
\partial_\nu u+2h_{\tilde g}=2he^{u/2} & \text{on }\partial\Sigma .
\end{cases}
\end{equation}
Integrating and using the Gauss--Bonnet theorem one gets the necessary condition
\begin{equation}\label{eq:GB}
\int_\Sigma Ke^{u}\dA+\int_{\partial\Sigma}he^{u/2}\ds=2\pi\chi(\Sigma).
\end{equation}

When $\partial\Sigma=\emptyset$ and $\Sigma=\Sph^2$ this is the Nirenberg problem. The conformal group of $\Sph^2$ is not compact, and this gives the Kazdan--Warner obstruction \cite{KW74}, which rules out, for instance, $K=1+\varepsilon x_1$. Under suitable symmetry assumptions the obstruction disappears. Moser \cite{Mo73} proved that every even function $K$ that is positive somewhere is the Gaussian curvature of a conformal metric on $\Sph^2$, and Chen and Ding \cite{CD88} extended this to an arbitrary closed subgroup $G$ of $O(3)$: if $K$ is $G$-invariant and positive somewhere, and the elements of $G$ have no common fixed point on $\Sph^2$, then $K$ is the Gaussian curvature of a $G$-invariant conformal metric (see also \cite{CD87,Ho86} and, in higher dimensions, \cite{Che89,ES86}). The proofs use that the centre of mass in $\R^3$ of a $G$-invariant density lies at the origin, so that Aubin's improvement \cite{Au79} of the Moser--Trudinger inequality applies. The problem of prescribing the curvature together with a group of isometries is discussed in \cite{Ka85}.

Problem \eqref{eq:main} on surfaces with boundary goes back to Cherrier \cite{Ch84} and Brendle \cite{Br02}. For more recent work see \cite{BCP25,BLS20,BLS25,BMP21,BRS26,CCS25,CL96,CBR18,JLMR22,LLLZ26,LH05,LSMR22,LSRSR25,LSRSR26,RS26,Ru24,St24}, and for classification results on the half-plane \cite{GM09,JWZ09,LZ95,Zh03}. If $\chi(\Sigma)\le 0$, existence results without symmetry are given in \cite{BLS25,LSMR22}. On the disk, $\chi(\Sigma)=1$, the functional to be minimized is bounded from below but not coercive, since, as on $\Sph^2$, the conformal group is not compact.

For $h\equiv0$ and without symmetry, Chang and Yang \cite{CY88} solved the problem on the hemisphere when the mean of $K$ is greater than $\max\{0,\max_{\partial\Sigma}K\}$. Cruz-Bl\'azquez and Ruiz \cite{CBR18} obtained minimizers on the disk for $K,h\ge0$ invariant under a group of orthogonal transformations without fixed points on $\partial\D$. Battaglia and L\'opez-Soriano \cite{BLS25} introduced a mean field formulation of \eqref{eq:main} and proved existence on the disk for $K\ge 0$, $K\not\equiv0$ and $h$ of arbitrary sign, both invariant under a rotation of order $k\ge2$. Battaglia and Reyes-S\'anchez \cite{BRS26} extended this to isometry groups without fixed points on the boundary and to surfaces with conical singularities and corners. Negative Gaussian curvature on the disk is studied in \cite{LSRSR25,LSRSR26,RS26}, and \cite{LSRSR26} removes the symmetry assumptions of \cite{LSRSR25} under conditions on $h$ and on the boundary behaviour of $K$ and $h$. In the existence results on the disk known to us in which $K$ is positive somewhere, $K$ is assumed to be non-negative, or to have a small negative part \cite[Theorem~1.2]{CBR18}, or conditions of a different nature are imposed \cite[Theorem~I(b)]{CY88}, \cite[Theorem~3.4]{CBR18}, \cite[Theorem~1.2]{LLLZ26}. As observed in \cite[Section~3]{BLS25}, when $K$ changes sign the mean field functional is defined only on an open subset of the Sobolev space, and it is not clear which assumptions prevent the minimizing sequences from approaching the boundary of this set. We show that this does not happen if the positive part of $h$ is small, and we describe the limit of the minimizing sequences in general.

Let $\Conf(\Sigma,\tilde g)$ be the group of diffeomorphisms $\psi$ of $\Sigma$, smooth up to the boundary and possibly reversing the orientation, such that $\psi^*\tilde g$ is conformal to $\tilde g$. When $\Sigma$ is a disk, $\Conf(\Sigma,\tilde g)$ is isomorphic to the isometry group of the hyperbolic plane, and we endow it with the topology of this Lie group, which does not depend on the isomorphism chosen.

\begin{theorem}\label{thm:main}
Let $(\Sigma,\tilde g)$ be a compact connected simply connected surface with non-empty smooth boundary, and let $H$ be a compact subgroup of $\Conf(\Sigma,\tilde g)$ whose elements have no common fixed point on $\partial\Sigma$. Let $K\in C^\infty(\Sigma)$ be $H$-invariant.
\begin{enumerate}[(a)]
\item If $K\ge 0$ and $K\not\equiv 0$, then for every $H$-invariant $h\in C^\infty(\partial\Sigma)$ there is a metric $g$ conformal to $\tilde g$ whose Gaussian curvature is $K$, for which the geodesic curvature of $\partial\Sigma$ is $h$, and such that every element of $H$ is an isometry of $g$.
\item If $K$ is positive somewhere, then for every $\Lambda>0$ there is $\varepsilon>0$ such that the same conclusion holds for every $H$-invariant $h\in C^\infty(\partial\Sigma)$ with $|h|\le\Lambda$ and $h\le\varepsilon$.
\end{enumerate}
\end{theorem}

Part (a) is contained in \cite[Theorem~1.2]{BRS26} (the case without singularities), once the group has been reduced to a group of isometries. For cyclic groups it is \cite[Theorem~1.1]{BLS25}. In part (b), $K$ may change sign and no smallness of its negative part is required. In particular, every $h\le0$ is allowed, and in this sense part (b) provides the boundary analogue of the spherical results in \cite{CD88,Mo73}. For $h\equiv 0$, the reflection $\sigma$ across $\partial\Sigma$ leads to the setting of \cite{CD88}, with a curvature that is in general only Lipschitz continuous. The fixed points of $\sigma$ are the points of $\partial\Sigma$, so the group generated by $H$ and $\sigma$ has no common fixed points if and only if $H$ has none on $\partial\Sigma$. A compact group of conformal transformations of a disk always has a fixed point in the interior (Lemma~\ref{lem:conjugate}). The condition on $K$ in part (b) is necessary, because \eqref{eq:GB} excludes every $h\le0$ if $K\le0$. If $K$ is positive at a point with finite $H$-orbit, the condition on $h$ can be made explicit (Proposition~\ref{prop:quantitative}).

\begin{corollary}\label{cor:large}
Let $\Sigma$, $H$ and $K$ be as in Theorem~\ref{thm:main}(b), and let $h\in C^\infty(\partial\Sigma)$ be $H$-invariant. Then there is $s_0>0$ such that $(sK,h)$ can be prescribed, with $H$ acting by isometries, for every $s\ge s_0$.
\end{corollary}

Without sign assumptions, the same argument gives a solution after a rescaling of the boundary curvature.

\begin{theorem}\label{thm:rescaled}
Let $\Sigma$ and $H$ be as in Theorem~\ref{thm:main}, let $K\in C^\infty(\Sigma)$ and $h\in C^\infty(\partial\Sigma)$ be $H$-invariant, and assume that $K$ or $h$ is positive somewhere. Then there are $t\ge 1$ and a metric $g$ conformal to $\tilde g$, for which every element of $H$ is an isometry, whose Gaussian curvature is $K$ and for which the geodesic curvature of $\partial\Sigma$ is $th$. If $t>1$, then $K$ is negative somewhere and $h$ is positive somewhere.
\end{theorem}

Since replacing $g$ by $t^2g$ divides $K$ by $t^2$ and $th$ by $t$, Theorem~\ref{thm:rescaled} equivalently says that $(sK,h)$ can be prescribed for some $s\in(0,1]$. The hypothesis that $K$ or $h$ is positive somewhere is necessary by \eqref{eq:GB}.

The solutions of \eqref{eq:main} on a disk are of two kinds, according to whether the total curvature $\int_\Sigma K\,dA_g$ is greater or less than $-2\pi$. They correspond to the two roots of the quadratic equation that defines the mean field formulation of \cite{BLS25}, which coincide when the total curvature is $-2\pi$ (Propositions~\ref{prop:branches} and~\ref{prop:Jminus}). In the proof of Theorem~\ref{thm:rescaled}, an interior minimum gives a solution of the first kind, while a minimizing sequence that approaches the boundary of the domain of the functional gives a metric with total curvature at most $-2\pi$. For $K\equiv-1$ and $h\equiv c\in(0,1]$ there is no solution, and the proof of Theorem~\ref{thm:rescaled} gives a geodesic disk of the hyperbolic plane with $t>1$ (Proposition~\ref{prop:hyperbolic}). Hence the hypothesis that $K$ is positive somewhere cannot be removed from Theorem~\ref{thm:main}(b), even for small $c>0$.

For $K<0$ everywhere, \cite{LSRSR26} obtains solutions with $t=1$, without symmetry, by min-max methods and a blow-up analysis, under conditions on $h$ and on the critical points on $\partial\D$ of $\Phi=\mathfrak h+\sqrt{\mathfrak h^2+K}$, where $\mathfrak h$ is the harmonic extension of $h$. For $K>0$ everywhere and $h>0$ or $h\equiv0$, \cite{LLLZ26} obtains solutions under a condition on $\Phi$ at a boundary maximum. For radial data we obtain $t=1$ by a shooting argument.

\begin{theorem}\label{thm:radial}
Let $K(z)=k(|z|)$ be a smooth radial function on the closed unit disk $\overline\D$, and assume that $k(0)>0$ and that there is $\rho_0\in(0,1)$ such that $k\ge0$ on $[0,\rho_0]$ and $k<0$ on $(\rho_0,1]$. Then for every $c\in\R$ with $c\neq\sqrt{-k(1)}$ there is a radial metric $g$ conformal to $|dz|^2$ on $\overline\D$ whose Gaussian curvature is $K$ and for which $\partial\D$ has constant geodesic curvature $c$.
\end{theorem}

In Theorem~\ref{thm:radial}, $K$ may be equal to $-1$ outside a small disk centred at the origin and have an arbitrarily small maximum. For $K\equiv-1$ the constant $c$ can be prescribed only if $c>1$, whereas Theorem~\ref{thm:radial} gives every $c\neq1$. For $c\le0$, and for small $c>0$, the result also follows from Theorem~\ref{thm:main}(b). The exceptional value cannot be removed in general, at least among radial metrics (Proposition~\ref{prop:exceptional}). Along the radial family the total curvature equals $-\pi\,u'(1)$. It tends to $0$ at one end of the family and, when the set of initial data for which the solution reaches $\partial\D$ is not the whole line, to $-\infty$ at its edge, so that both kinds of solutions and the degenerate case occur (Proposition~\ref{prop:radialbranches}).

The assumption on fixed points cannot be dropped. At the end of Section~\ref{sec:proof} we use a Kazdan--Warner type identity \cite[Proposition~2.7]{JLMR22} to show that, on the hemisphere, $K=f_1(x_1)$ and $h=f_2(x_1)$ are not the curvatures of any conformal metric if $f_1$ and $f_2$ are non-decreasing and not both constant (Corollary~\ref{cor:sharp}). Choosing, for $0<a<1$ and $c\ge0$,
\[
K=1+a\,x_1>0,\qquad h=c\,(x_1-1)\le0,
\]
we obtain data that satisfy the assumptions on $K$ and $h$ in (a) and (b) and are invariant under the reflection $(x_1,x_2,x_3)\mapsto(x_1,-x_2,x_3)$, whose fixed points on the boundary are $\pm e_1$.

In Section~\ref{sec:singular}, the argument of Theorem~\ref{thm:main}(b) extends the existence results of \cite{BRS26} for surfaces with conical singularities and corners to sign-changing $K$ when the positive part of $h$ is small. In the subcritical case no symmetry is needed.

The paper is organized as follows. After reducing the problem to the hemisphere and a group of rotations and reflections (Section~\ref{sec:reduction}), we recall the mean field formulation of \cite{BLS25} (Section~\ref{sec:variational}). Section~\ref{sec:proof} contains the proofs of Theorems~\ref{thm:main} and~\ref{thm:rescaled} along with the Kazdan--Warner obstruction. Finally, we examine the two kinds of solutions and the hyperbolic case in Section~\ref{sec:branches}, prove Theorem~\ref{thm:radial} in Section~\ref{sec:radial}, and treat conical singularities and corners in Section~\ref{sec:singular}.

%=================================================================
\section{Reduction to the hemisphere}\label{sec:reduction}
%=================================================================

We will repeatedly use the following observation. Let $\psi\colon(\Sigma_1,g_1)\to(\Sigma_2,g_2)$ be a conformal diffeomorphism between compact surfaces with boundary. If $g$ is a metric conformal to $g_2$ with Gaussian curvature $K$ and boundary geodesic curvature $h$, then $\psi^*g$ is conformal to $g_1$, has Gaussian curvature $K\circ\psi$ and boundary geodesic curvature $h\circ\psi$, and $\psi^{-1}\gamma\psi$ is an isometry of $\psi^*g$ for every isometry $\gamma$ of $g$, because $\psi\colon(\Sigma_1,\psi^*g)\to(\Sigma_2,g)$ is an isometry.

Let $\So=\{x\in\Sph^2\colon x_3\ge0\}$ be the hemisphere with the round metric $g_0$, let $\Gamma=\partial\So$, let $dA$ and $ds$ be the area and length elements of $g_0$, and let $\nu=-e_3$ along $\Gamma$ be the outward normal. Since $K_{g_0}=1$ and $h_{g_0}=0$, problem \eqref{eq:main} on $\So$ reads
\begin{equation}\label{eq:P}
\tag{$P_{K,h}$}
\begin{cases}
-\Delta u+2=2Ke^{u} & \text{in }\So,\\[2pt]
\partial_\nu u=2he^{u/2} & \text{on }\Gamma .
\end{cases}
\end{equation}

\begin{lemma}\label{lem:uniformization}
Every compact connected simply connected surface with non-empty smooth boundary $(\Sigma,\tilde g)$ is conformally diffeomorphic to $(\So,g_0)$.
\end{lemma}

\begin{proof}
A compact simply connected surface with non-empty boundary is homeomorphic to a closed disk, and the result follows from the uniformization theorem (see the proof of \cite[Proposition~3.1]{LSMR22}).
\end{proof}

Let $S\colon\So\to\overline{\D}$, $S(x)=(x_1+ix_2)/(1+x_3)$, be the stereographic projection from $-e_3$. It is a conformal diffeomorphism onto the closed unit disk with $S(e_3)=0$ and $S(\Gamma)=\partial\D$. Let $g_{\mathbb H}=4|dz|^2/(1-|z|^2)^2$ be the hyperbolic metric on $\D$. We denote by $O(2)$ the group of isometries of $(\So,g_0)$, formed by the rotations about the $x_3$-axis and the reflections across vertical planes through $e_3$, and by $\rho_k\in O(2)$ the rotation of angle $2\pi/k$.

\begin{lemma}\label{lem:confgroup}
The map $\psi\mapsto S\psi S^{-1}$ is an isomorphism from $\Conf(\So,g_0)$ onto the group formed by the maps $z\mapsto e^{i\theta}\frac{z-a}{1-\bar az}$, with $\theta\in\R$ and $a\in\D$, and their compositions with $z\mapsto\bar z$, that is, onto $\Isom(\D,g_{\mathbb H})$.
\end{lemma}

\begin{proof}
If $\psi\in\Conf(\So,g_0)$, then $S\psi S^{-1}$ restricts to a conformal diffeomorphism of $\D$, which is holomorphic or antiholomorphic according to whether it preserves the orientation. By the Schwarz lemma it is one of the maps in the statement. Conversely, these maps extend to conformal diffeomorphisms of $\overline\D$, and they are exactly the isometries of $(\D,g_{\mathbb H})$.
\end{proof}

\begin{lemma}\label{lem:conjugate}
Let $H$ be a compact subgroup of $\Conf(\So,g_0)$. Then $H$ has a fixed point in the interior of $\So$, and there is $\psi\in\Conf(\So,g_0)$ such that $\psi H\psi^{-1}\subset O(2)$.
\end{lemma}

\begin{proof}
By Lemma~\ref{lem:confgroup}, $SHS^{-1}$ is a compact group of isometries of the hyperbolic plane $(\D,g_{\mathbb H})$, so its orbits are bounded. Since $(\D,g_{\mathbb H})$ is a complete CAT$(0)$ space, the group has a fixed point $a\in\D$ \cite[Corollary~II.2.8]{BH99}. Let $\phi_a(z)=(z-a)/(1-\bar az)$ and $\psi=S^{-1}\phi_aS$. Then $\psi H\psi^{-1}$ fixes $e_3$, and the isometries of $(\D,g_{\mathbb H})$ fixing $0$ are the maps $z\mapsto e^{i\theta}z$ and $z\mapsto e^{i\theta}\bar z$, which correspond under $S$ to the elements of $O(2)$.
\end{proof}

\begin{lemma}\label{lem:O2}
Let $G$ be a closed subgroup of $O(2)$. The elements of $G$ have no common fixed point on $\Gamma$ if and only if $\rho_k\in G$ for some $k\ge2$.
\end{lemma}

\begin{proof}
A rotation $\rho_k$ with $k\ge2$ has no fixed point on $\Gamma$. Conversely, $G\cap SO(2)$ is a closed subgroup of $SO(2)$, hence either $SO(2)$ itself, which contains $\rho_2$, or a finite cyclic group $\langle\rho_m\rangle$, and we are done unless it is trivial. In that case the determinant is injective on $G$, so $G\subset\{\mathrm{id},\sigma\}$ for some reflection $\sigma$, which fixes the two points in which its plane meets $\Gamma$.
\end{proof}

Now let $\Sigma$, $H$, $K$, $h$ be as in Theorem~\ref{thm:main} or Theorem~\ref{thm:rescaled}. By Lemmas~\ref{lem:uniformization} and~\ref{lem:conjugate}, there is a conformal diffeomorphism $\Theta\colon(\Sigma,\tilde g)\to(\So,g_0)$ such that $G=\Theta H\Theta^{-1}$ is a closed subgroup of $O(2)$. Its elements have no common fixed point on $\Gamma=\Theta(\partial\Sigma)$, so $\rho_k\in G$ for some $k\ge2$ by Lemma~\ref{lem:O2}, and $K\circ\Theta^{-1}$, $h\circ\Theta^{-1}$ are $G$-invariant. If $v$ is a $G$-invariant solution of $(P_{K\circ\Theta^{-1},\,th\circ\Theta^{-1}})$, then every element of $G$ is an isometry of $e^{v}g_0$ and, by the observation at the beginning of this section, $g=\Theta^*(e^{v}g_0)$ is the metric sought for $(K,th)$. Therefore, from now on, $(\Sigma,\tilde g)=(\So,g_0)$, $G$ is a closed subgroup of $O(2)$ containing $\rho_k$ for some $k\ge2$, $K$ and $h$ are $G$-invariant, and we look for $G$-invariant solutions of \eqref{eq:P}.

%=================================================================
\section{The variational setting}\label{sec:variational}
%=================================================================

Let $d\gamma$ be the Haar measure of $G$ normalized by $\int_Gd\gamma=1$. Since $G$ is compact, it is invariant under left and right translations and under $\gamma\mapsto\gamma^{-1}$. The elements of $G$ are isometries of $g_0$ that preserve $\Gamma$, $dA$ and $ds$. Let
\[
\Fix=\{u\in L^2(\So)\colon u\circ\gamma=u\ \text{a.e., for every }\gamma\in G\},
\]
let $\Hb(\So)=\{u\in H^1(\So)\colon \int_{\So}u\dA=0\}$ with the scalar product $\langle u,v\rangle=\int_{\So}\nabla u\cdot\nabla v\dA$, and let $E=\Hb(\So)\cap\Fix$, a closed subspace. The next lemma is a form of the principle of symmetric criticality \cite{Pa79}.

\begin{lemma}\label{lem:symm}
Let $\ell$ be a continuous linear form on $\Hb(\So)$ such that $\ell(\varphi\circ\gamma)=\ell(\varphi)$ for all $\varphi$ and $\gamma\in G$. If $\ell$ vanishes on $E$, then $\ell=0$.
\end{lemma}

\begin{proof}
Let $w\in\Hb(\So)$ with $\ell(\varphi)=\langle w,\varphi\rangle$. Since $\gamma$ is an isometry preserving $dA$, the map $u\mapsto u\circ\gamma$ is a unitary operator of $\Hb(\So)$ and its adjoint is $u\mapsto u\circ\gamma^{-1}$. Hence $\langle w\circ\gamma^{-1}-w,\varphi\rangle=\ell(\varphi\circ\gamma)-\ell(\varphi)=0$ for all $\varphi$, so $w\in\Fix$ and therefore $w\in E$. Thus $\langle w,w\rangle=\ell(w)=0$.
\end{proof}

\begin{lemma}\label{lem:symmetrization}
Let $w\in C^\infty(\So)$ and define
\[
w^G(x)=\log\int_Ge^{w(\gamma x)}\,d\gamma,\qquad w_G(x)=2\log\int_Ge^{w(\gamma x)/2}\,d\gamma .
\]
Then $w^G$ and $w_G$ are smooth and $G$-invariant. The function $w^G$ satisfies
\[
\int_{\So}Ke^{w^G}\dA=\int_{\So}Ke^{w}\dA,
\]
and $w_G$ satisfies
\[
\int_\Gamma he^{w_G/2}\ds=\int_\Gamma he^{w/2}\ds,\qquad \int_{\So}|K|e^{w_G}\dA\le\int_{\So}|K|e^{w}\dA .
\]
\end{lemma}

\begin{proof}
$G$ is a compact Lie group acting smoothly on $\So$, so $w^G$ and $w_G$ are smooth, and they are $G$-invariant by the invariance of $d\gamma$. By Fubini's theorem and the invariance of $dA$ and of $K$,
\[
\begin{aligned}\int_{\So}Ke^{w^G}\dA&=\int_G\int_{\So}K(x)e^{w(\gamma x)}\,dA\,d\gamma\\&=\int_G\int_{\So}K(\gamma^{-1}y)e^{w(y)}\,dA\,d\gamma=\int_{\So}Ke^{w}\dA,\end{aligned}
\]
and the same computation on $\Gamma$ gives the identity for $h$. Finally, by the Cauchy--Schwarz inequality,
\[
e^{w_G}=\Big(\int_Ge^{w\circ\gamma/2}\,d\gamma\Big)^2\le\int_Ge^{w\circ\gamma}\,d\gamma ,
\]
and the last assertion follows as the first.
\end{proof}

Recall the mean field formulation of \cite{BLS25}. For $u\in H^1(\So)$ let
\[
\begin{aligned}
A(u)&=\int_{\So}e^{u}\dA, &\qquad B(u)&=\int_\Gamma e^{u/2}\ds,\\
\alpha(u)&=\int_{\So}Ke^{u}\dA, &\qquad \beta(u)&=\int_\Gamma he^{u/2}\ds .
\end{aligned}
\]
By the Moser--Trudinger inequality on $\So$ and its trace version (see \cite{BLS25,CY88,CBR18,LL05}), there is $C>0$ such that, for every $u\in\Hb(\So)$,
\begin{equation}\label{eq:MT}
\log A(u)\le\frac1{8\pi}\int_{\So}|\nabla u|^2\dA+C,\qquad\log B(u)\le\frac1{16\pi}\int_{\So}|\nabla u|^2\dA+C .
\end{equation}
Applying \eqref{eq:MT} to $\pm pu$, $p>0$, shows that $e^{|u|}$ is bounded in every $L^p(\So)$ and $L^p(\Gamma)$, $p<\infty$, when $u$ varies in a bounded subset of $\Hb(\So)$. Since $|e^{s}-e^{t}|\le|s-t|(e^{s}+e^{t})$, the Cauchy--Schwarz inequality and the compactness of the embedding $H^1(\So)\hookrightarrow L^2(\So)$ and of the trace $H^1(\So)\to L^2(\Gamma)$ give:

\begin{lemma}\label{lem:compact}
If $u_n\rightharpoonup u$ weakly in $\Hb(\So)$, then $A(u_n)$, $B(u_n)$, $\alpha(u_n)$ and $\beta(u_n)$ converge to $A(u)$, $B(u)$, $\alpha(u)$ and $\beta(u)$.
\end{lemma}

For $(\alpha,\beta)\in\R^2$ let $q=\beta^2+8\pi\alpha$ and, when $q\ge0$, $D=\sqrt q+\beta$. On
\[
\mathcal O=\{(\alpha,\beta)\colon q>0,\ D>0\}
\]
we define
\[
F(\alpha,\beta)=8\pi\Big(\log D+\frac{\beta}{D}\Big),\qquad C(\alpha,\beta)=\frac{4\pi}{D},
\]
and, on $\mathcal U=\{u\in\Hb(\So)\colon(\alpha(u),\beta(u))\in\mathcal O\}$,
\begin{equation}\label{eq:J}
J(u)=\frac12\int_{\So}|\nabla u|^2\dA-F\big(\alpha(u),\beta(u)\big).
\end{equation}

The number $C(\alpha(u),\beta(u))$ is the constant $C(u)$ of \cite[(2.2)]{BLS25}.

\begin{lemma}\label{lem:F}
\begin{enumerate}[(i)]
\item The pair $(\alpha,\beta)$ belongs to $\mathcal O$ if and only if $\alpha>-\beta_+^2/(8\pi)$, where $\beta_+=\max\{\beta,0\}$. In particular, $\mathcal U=\{u\colon \alpha(u)>0\}$ if $h\le0$, and $\mathcal U=\Hb(\So)$ if $K\ge0$, $K\not\equiv0$.
\item The function $F$ is smooth on $\mathcal O$, with $\partial_\alpha F=2C^2$ and $\partial_\beta F=4C$. Moreover, $C^2\alpha+C\beta=2\pi$.
\item On $\mathcal O$ we have $\beta/D\le1$, and also $\beta/D\le0$ if $\beta\le0$.
\end{enumerate}
\end{lemma}

\begin{proof}
If $\beta>0$, then $D>0$ as soon as $q>0$. If $\beta\le0$, then $D>0$ if and only if $\sqrt q>|\beta|$, that is, $\alpha>0$. This gives (i). For (ii), $\partial_\alpha D=4\pi/\sqrt q$ and $\partial_\beta D=D/\sqrt q$, so
\[
\partial_\alpha F=8\pi\,\partial_\alpha D\,\frac{D-\beta}{D^2}=\frac{32\pi^2}{D^2},\qquad
\partial_\beta F=8\pi\Big(\frac{D-\beta}{\sqrt q\,D}+\frac1D\Big)=\frac{16\pi}{D},
\]
and $C^2\alpha+C\beta=2\pi$ is equivalent to $(D-\beta)^2=q$. Finally $D-\beta=\sqrt q>0$.
\end{proof}

By (i), $\mathcal U$ is the set $H_1$ of \cite[Proposition~2.4]{BLS25}. The next result is \cite[Propositions~2.1 and 2.4]{BLS25}. We include the proof because a variant of it is used in Section~\ref{sec:proof}.

\begin{proposition}\label{prop:meanfield}
The functional $J$ is of class $C^1$ on $\mathcal U$.   If $u\in\mathcal U$ and $dJ(u)=0$, then $u+2\log C(\alpha(u),\beta(u))$ is a smooth solution of \eqref{eq:P}.
\end{proposition}

\begin{proof}
By \eqref{eq:MT}, $\alpha$ and $\beta$ are of class $C^1$ on $H^1(\So)$, with
\[
d\alpha(u)[\varphi]=\int_{\So}Ke^{u}\varphi\dA,\qquad d\beta(u)[\varphi]=\frac12\int_\Gamma he^{u/2}\varphi\ds ,
\]
so $J\in C^1(\mathcal U)$. Let $C=C(\alpha(u),\beta(u))$. By Lemma~\ref{lem:F}(ii), $dJ(u)=0$ means that
\[
\int_{\So}\nabla u\cdot\nabla\varphi\dA=2C^2\int_{\So}Ke^{u}\varphi\dA+2C\int_\Gamma he^{u/2}\varphi\ds\qquad\text{for all }\varphi\in\Hb(\So).
\]
Writing a general $\varphi\in H^1(\So)$ as $(\varphi-\bar\varphi)+\bar\varphi$, with $\bar\varphi=\frac1{2\pi}\int\varphi$, and using $2C^2\alpha+2C\beta=4\pi$, we obtain the weak form of
\[
-\Delta u+2=2C^2Ke^{u}\ \text{ in }\So,\qquad \partial_\nu u=2Che^{u/2}\ \text{ on }\Gamma .
\]
Hence $v=u+2\log C$ is a weak solution of \eqref{eq:P}. Since $e^{v}\in L^p(\So)$ and $e^{v/2}\in L^p(\Gamma)$ for all $p<\infty$, standard elliptic regularity for the Neumann problem gives $v\in C^\infty(\So)$.
\end{proof}

The functional $J$ is related to the energy
\begin{equation}\label{eq:I}
\begin{aligned}
I_{K,h}(u)&=Q(u)-2\int_{\So}Ke^{u}\dA-4\int_\Gamma he^{u/2}\ds,\\
Q(u)&=\int_{\So}\Big(\frac12|\nabla u|^2+2u\Big)\dA,
\end{aligned}
\end{equation}
whose critical points in $H^1(\So)$ are the solutions of \eqref{eq:P}. Since $Q(u+c)=Q(u)+4\pi c$, for fixed $u$ and $s\in(0,\infty)$ we have
\[
I_{K,h}(u+2\log s)=Q(u)+8\pi\log s-2\alpha(u)s^2-4\beta(u)s ,
\]
and the critical points of this function of $s$ are the positive roots of
\begin{equation}\label{eq:roots}
\alpha(u)s^2+\beta(u)s=2\pi .
\end{equation}
The roots of \eqref{eq:roots} are of the form $4\pi/(\beta\pm\sqrt q)$, and $C(\alpha,\beta)$ is the one at which $2\alpha s+\beta=\sqrt q>0$. When $(\alpha(u),\beta(u))\in\mathcal O$, it is the smallest positive root of \eqref{eq:roots}, and it is a local maximum. It is the only positive root if $\alpha(u)\ge0$, and the smaller of two positive roots if $\alpha(u)<0$.  Substituting this root, we obtain
\[
I_{K,h}\big(u+2\log C(\alpha(u),\beta(u))\big)=J(u)+8\pi\log(4\pi)-4\pi,\qquad u\in\mathcal U .
\]
Moreover, $\mathcal O$ is invariant under   $(\alpha,\beta)\mapsto(\lambda^2\alpha,\lambda\beta)$ for every $\lambda>0$, and $C(\lambda^2\alpha,\lambda\beta)=C(\alpha,\beta)/\lambda$.

The rotational symmetry enters via the following improved Moser--Trudinger inequality.

\begin{proposition}[{\cite[Proposition~3.4]{BLS25}}]\label{prop:improved}
Let $k\ge2$. For every $\varepsilon>0$ there is $C_\varepsilon>0$ such that
\[
\log\Big(\sqrt{B(u)^2+8\pi A(u)}+B(u)\Big)\le\frac{1+\varepsilon}{32\pi}\int_{\So}|\nabla u|^2\dA+C_\varepsilon
\]
for every $u\in\Hb(\So)$ with $u\circ\rho_k=u$.
\end{proposition}

%=================================================================
\section{Proof of the theorems}\label{sec:proof}
%=================================================================

Recall that $G$ contains $\rho_k$ for some $k\ge2$ and that $K$, $h$ are $G$-invariant. Since $G$ preserves $dA$, $ds$ and $\Gamma$, the set $\mathcal U$ is $G$-invariant and $J(u\circ\gamma)=J(u)$. Let $\mathcal U_G=\mathcal U\cap E$, an open subset of $E$.

\begin{lemma}\label{lem:nonempty}
If $K$ or $h$ is positive somewhere, then $\mathcal U_G\neq\emptyset$.
\end{lemma}

\begin{proof}
Since $\alpha(u+c)=e^{c}\alpha(u)$ and $\beta(u+c)=e^{c/2}\beta(u)$, the set $\{u\in H^1(\So)\colon(\alpha(u),\beta(u))\in\mathcal O\}$ is invariant under the addition of constants, and it suffices to find a $G$-invariant smooth function in it.

Suppose first that $K(x_0)>0$, and let $\varphi\in C^\infty(\So)$, $0\le\varphi\le1$, be supported in $\{K>0\}$ with $\varphi=1$ near $x_0$. For $c>0$ large, the function $w=c\varphi$ satisfies
\[
\alpha(w)=\int_{\So}Ke^{w}\dA\ge e^{c}\int_{\{\varphi=1\}}K\dA-\|K\|_\infty|\So|>0 .
\]
By Lemma~\ref{lem:symmetrization}, $\alpha(w^G)=\alpha(w)>0$, and $(\alpha(w^G),\beta(w^G))\in\mathcal O$ by Lemma~\ref{lem:F}(i).

Suppose now that $h\ge\delta>0$ on an arc $I\subset\Gamma$, and let $I'\subset I$ be an arc of length $\ell$ at distance greater than $\eta$ from $\Gamma\setminus I$. Let $N_\eta$ be the $\eta$-neighbourhood of $I'$, which does not meet $\Gamma\setminus I$. Let $\varphi\in C^\infty(\So)$, $0\le\varphi\le1$, be supported in $N_\eta$ with $\varphi=1$ on $I'$, and let $w=c\varphi$. Then
\[
\beta(w)\ge\delta\ell e^{c/2}-\|h\|_\infty|\Gamma|,\qquad \int_{\So}|K|e^{w}\dA\le\|K\|_\infty\big(|N_\eta|e^{c}+|\So|\big),
\]
and $|N_\eta|\le2\ell\eta$ for $\eta$ small. Choosing $\eta<\delta^2\ell/(16\pi\|K\|_\infty)$ (any $\eta$ if $K\equiv0$) and then $c$ large, we get
\[
\beta(w)>0,\qquad \beta(w)^2>8\pi\int_{\So}|K|e^{w}\dA .
\]
By Lemma~\ref{lem:symmetrization}, $\beta(w_G)=\beta(w)>0$ and
\[
\beta(w_G)^2+8\pi\alpha(w_G)\ge\beta(w)^2-8\pi\int_{\So}|K|e^{w}\dA>0 ,
\]
so $(\alpha(w_G),\beta(w_G))\in\mathcal O$.
\end{proof}

\begin{lemma}\label{lem:coercive}
There is $C_1>0$, depending only on $k$ and on bounds for $\|K\|_\infty$ and $\|h\|_\infty$, such that
\[
J(u)\ge\frac18\int_{\So}|\nabla u|^2\dA-C_1\qquad\text{for every }u\in\mathcal U_G .
\]
\end{lemma}

\begin{proof}
Let $M=\max\{1,\|h\|_\infty,\|K\|_\infty^{1/2}\}$. Since $|\beta|\le MB$ and $\alpha\le M^2A$, we have
\[
D(\alpha(u),\beta(u))\le M\Big(\sqrt{B(u)^2+8\pi A(u)}+B(u)\Big),
\]
and $F\le8\pi\log D+8\pi$ by Lemma~\ref{lem:F}(iii). Since $u\circ\rho_k=u$ for $u\in\mathcal U_G$, Proposition~\ref{prop:improved} with $\varepsilon=\frac12$ gives
\[
J(u)\ge\Big(\frac12-\frac38\Big)\int_{\So}|\nabla u|^2\dA-8\pi\big(\log M+C_{1/2}+1\big). \qedhere
\]
\end{proof}

Assume that $K$ or $h$ is positive somewhere, which holds in both cases of Theorem~\ref{thm:main}. By Lemmas~\ref{lem:nonempty} and~\ref{lem:coercive}, $m=\inf_{\mathcal U_G}J$ is finite. Let $(u_n)\subset\mathcal U_G$ with $J(u_n)\to m$. By Lemma~\ref{lem:coercive} and the Poincar\'e inequality, $(u_n)$ is bounded, so after passing to a subsequence $u_n\rightharpoonup u_0$ weakly in $\Hb(\So)$, with $u_0\in E$. By Lemma~\ref{lem:compact}, $\alpha_n=\alpha(u_n)$ and $\beta_n=\beta(u_n)$ converge to $\alpha_0=\alpha(u_0)$ and $\beta_0=\beta(u_0)$. Let $q_0=\beta_0^2+8\pi\alpha_0\ge0$ and $D_0=\sqrt{q_0}+\beta_0\ge0$.

\begin{lemma}\label{lem:dichotomy}
One of the following holds:
\begin{enumerate}[(i)]
\item $q_0>0$, and $u_0\in\mathcal U_G$ is a minimizer of $J$ on $\mathcal U_G$;
\item $q_0=0$, $\beta_0=D_0>0$ and $\alpha_0=-\beta_0^2/(8\pi)<0$.
\end{enumerate}
\end{lemma}

\begin{proof}
We have $D_n=D(\alpha_n,\beta_n)\to D_0$. We exclude $D_0=0$ as in \cite[proof of Theorem~1.2]{BLS25} for $\chi(\Sigma)=0$. If $D_0=0$, then, by Lemma~\ref{lem:F}(iii),
\[
J(u_n)\ge-F(\alpha_n,\beta_n)\ge-8\pi\log D_n-8\pi\to+\infty ,
\]
which is impossible. Hence $D_0>0$. If $q_0=0$, this is (ii). If $q_0>0$, then $u_0\in\mathcal U_G$, and $J(u_0)\le m$ by the continuity of $F$ and the weak lower semicontinuity of the Dirichlet integral.
\end{proof}

In case (ii) we say that $u_0$ lies on the \emph{fold}.

\begin{proof}[Proof of Theorem~\ref{thm:main}]
In case (a), $\alpha_0>0$, so $u_0$ does not lie on the fold.

In case (b), by the proof of Lemma~\ref{lem:nonempty} there is $w\in E$, depending only on $G$ and $K$, with $\alpha(w)>0$. For $|h|\le\Lambda$, the point $(\alpha(w),\beta(w))$ stays in a compact subset of $(0,\infty)\times\R$, hence $m\le J(w)\le m_0$ with $m_0$ independent of $h$. By Lemma~\ref{lem:coercive},
\[
\int_{\So}|\nabla u_0|^2\dA\le8(m_0+C_1),
\]
and then \eqref{eq:MT} gives $\beta_0\le\varepsilon B_0$ if $h\le\varepsilon$, with $B_0$ independent of $h$ and $\varepsilon$. If $u_0$ lay on the fold, then $F(\alpha_n,\beta_n)\to8\pi(\log\beta_0+1)$, so that
\[
m_0\ge m\ge-8\pi(\log\beta_0+1),\qquad\text{and therefore}\qquad \beta_0\ge e^{-1-m_0/(8\pi)} .
\]
This is impossible if $\varepsilon B_0<e^{-1-m_0/(8\pi)}$.

Hence, in both cases, $u_0$ minimizes $J$ on the open subset $\mathcal U_G$ of $E$, and $dJ(u_0)$ vanishes on $E$. Since $J$ and $u_0$ are $G$-invariant, the linear form $dJ(u_0)$ is $G$-invariant, and by Lemma~\ref{lem:symm} $dJ(u_0)=0$. By Proposition~\ref{prop:meanfield}, $v=u_0+2\log C(\alpha_0,\beta_0)$ is a smooth $G$-invariant solution of \eqref{eq:P}, so every element of $G$ is an isometry of $e^{v}g_0$.
\end{proof}

\begin{proof}[Proof of Corollary~\ref{cor:large}]
For $s$ large, Theorem~\ref{thm:main}(b) applies to $(K,h/\sqrt s)$ with $\Lambda=1+\max|h|$. If $g$ realizes these curvatures, $g/s$ realizes $(sK,h)$.
\end{proof}

If $K$ is positive at a point with finite orbit, the smallness condition on $h$ can be made explicit. For $h\in C^\infty(\Gamma)$ let $\eta_\pm=\max_\Gamma\max\{\pm h,0\}$.

\begin{proposition}\label{prop:quantitative}
Let $G$ and $K$ be as in Section~\ref{sec:reduction}, and let $x_0$ be an interior point of $\So$ with $K(x_0)>0$ whose $G$-orbit has $N<\infty$ elements. Then there is $c_0>0$, depending only on $G$, $K$ and $x_0$, such that \eqref{eq:P} has a $G$-invariant solution for every $G$-invariant $h\in C^\infty(\Gamma)$ with
\[
\eta_+\,(1+\eta_-)^{2N-1}\le c_0 .
\]
\end{proposition}

\begin{proof}
As in the proof of Theorem~\ref{thm:main}, it suffices to show that $u_0$ does not lie on the fold. This is clear if $\eta_+=0$, since then $\beta_0\le0$. Let $\eta_+>0$, and let $M$ denote constants that depend only on $G$, $K$ and $x_0$.

For $u\in H^1(\So)$ with $(\alpha(u),\beta(u))\in\mathcal O$ and mean $\bar u$ we have
\begin{equation}\label{eq:Jtilde}
J(u-\bar u)=Q(u)-F(\alpha(u),\beta(u)),
\end{equation}
since both $Q(u)$ and $F(\alpha(u),\beta(u))$ increase by $4\pi c$ when $u$ is replaced by $u+c$.

We use the coordinate $z=S(x)\in\overline\D$, in which $G$ acts by linear isometries. Let $z_1,\dots,z_N$ be the points of the orbit of $S(x_0)$ and, for $\mu\ge1$, let
\[
b_\mu(z)=-2\sum_{j=1}^N\log\big(\mu^{-2}+|z-z_j|^2\big)-2\log\mu ,
\]
which is $G$-invariant. As $\mu\to\infty$, the measures $e^{b_\mu}\dA$ converge to a combination of the Dirac masses at $z_1,\dots,z_N$ with positive coefficients. Hence there are $\mu_0\ge1$ and $\delta>0$ with $\alpha(b_\mu)\ge\delta$ for $\mu\ge\mu_0$. Since the points $z_j$ are interior, $e^{b_\mu/2}\le M/\mu$ on $\Gamma$.

We estimate $Q(b_\mu)$. The Dirichlet integral is conformally invariant, each summand of $b_\mu$ has Dirichlet integral at most $32\pi\log\mu+M$, and the mixed terms are bounded because $|z-z_i|^{-1}|z-z_j|^{-1}$ is integrable for $i\ne j$. Therefore
\[
\int_{\So}|\nabla b_\mu|^2\dA\le32\pi N\log\mu+M,\qquad \int_{\So}b_\mu\dA\le-4\pi\log\mu+M ,
\]
and
\[
Q(b_\mu)\le8\pi(2N-1)\log\mu+M .
\]
Take $\mu=\mu_0(1+\eta_-)$. Then $\beta(b_\mu)\ge-M$. Since $F$ is increasing in $\alpha$ and in $\beta$ by Lemma~\ref{lem:F}(ii), we get $F(\alpha(b_\mu),\beta(b_\mu))\ge F(\delta,-M)$, and \eqref{eq:Jtilde} gives
\begin{equation}\label{eq:mupper}
m\le8\pi(2N-1)\log(1+\eta_-)+M .
\end{equation}

Suppose now that $u_0$ lies on the fold. By the weak lower semicontinuity of the Dirichlet integral,
\[
m\ge\frac12\int_{\So}|\nabla u_0|^2\dA-8\pi(\log\beta_0+1).
\]
Here $\beta_0\le\eta_+B(u_0)$, and Proposition~\ref{prop:improved} with $\varepsilon=\frac12$ gives
\[
8\pi\log B(u_0)\le\frac38\int_{\So}|\nabla u_0|^2\dA+M .
\]
Hence $m\ge-8\pi\log\eta_+-M$. Together with \eqref{eq:mupper} this yields $\eta_+(1+\eta_-)^{2N-1}\ge e^{-M}$, which is false if $c_0$ is small.
\end{proof}

\begin{proof}[Proof of Theorem~\ref{thm:rescaled}]
If $u_0$ does not lie on the fold, the proof of Theorem~\ref{thm:main} gives a solution with $t=1$. Assume that $u_0$ lies on the fold, so that $q_0=0$, $\beta_0>0$ and $D_0=\beta_0$.

Regard $F$ as a function of $\beta$ and $q$,
\[
F=8\pi\Big(\log(\sqrt q+\beta)+\frac{\beta}{\sqrt q+\beta}\Big).
\]
A direct computation gives
\[
\partial_qF=\frac{4\pi}{(\sqrt q+\beta)^2},\qquad\partial_\beta F=\frac{8\pi(2\sqrt q+\beta)}{(\sqrt q+\beta)^2},
\]
which are continuous up to $q=0$. Hence $F$ is of class $C^1$ on $\{q\ge0,\ \beta>0\}$, and, written in terms of $(\alpha,\beta)$, its derivatives at a point with $q=0$ are still $\partial_\alpha F=2C^2$ and $\partial_\beta F=4C$, with $C=4\pi/\beta$.

Since $u\mapsto(\alpha(u),\beta(u))$ is of class $C^1$ on $H^1(\So)$, it follows that $J$ extends continuously to $u_0$ along $\mathcal U_G$. Moreover, if $\varphi\in\Hb(\So)$ and $u_0+\varepsilon\varphi\in\mathcal U$ for all small $\varepsilon>0$, the function $\varepsilon\mapsto J(u_0+\varepsilon\varphi)$ is differentiable at $\varepsilon=0^+$ with derivative $\ell_1(\varphi)$, where
\[
\begin{aligned}\ell_1(\varphi)&=\int_{\So}\nabla u_0\cdot\nabla\varphi\dA-2C_0^2\int_{\So}Ke^{u_0}\varphi\dA-2C_0\int_\Gamma he^{u_0/2}\varphi\ds,\\
\ell_2(\varphi)&=\beta_0\int_\Gamma he^{u_0/2}\varphi\ds+8\pi\int_{\So}Ke^{u_0}\varphi\dA,\end{aligned}
\]
with $C_0=4\pi/\beta_0$, are the derivatives at $u_0$ of $J$ and of $q(u)=\beta(u)^2+8\pi\alpha(u)$. In particular $J(u_0)\le m$.

If $\varphi\in E$ and $\ell_2(\varphi)>0$, then $u_0+\varepsilon\varphi\in\mathcal U_G$ for small $\varepsilon>0$, so $J(u_0+\varepsilon\varphi)\ge m\ge J(u_0)$, and therefore $\ell_1(\varphi)\ge0$.

The form $\ell_2$ does not vanish on $E$. Otherwise, being $G$-invariant, it would vanish on $\Hb(\So)$ by Lemma~\ref{lem:symm}, so that $\ell_2(\varphi)=c\int_{\So}\varphi\dA$ for all $\varphi\in H^1(\So)$ and some constant $c$. Fix $\phi\in C^\infty(\Gamma)$ and, in Fermi coordinates $(s,r)$ along $\Gamma$, let $\varphi_\delta(s,r)=\phi(s)\eta(r/\delta)$ with $\eta\in C^\infty([0,\infty))$, $\eta(0)=1$ and $\eta=0$ on $[1,\infty)$. Then $\varphi_\delta\in H^1(\So)$, $\varphi_\delta|_\Gamma=\phi$ and $\|\varphi_\delta\|_{L^1(\So)}=O(\delta)$, so that $\int_{\So}Ke^{u_0}\varphi_\delta\dA\to0$ and $c\int_{\So}\varphi_\delta\dA\to0$ as $\delta\to0$. Letting $\delta\to0$ in $\ell_2(\varphi_\delta)=c\int\varphi_\delta$ we would get $\int_\Gamma he^{u_0/2}\phi\ds=0$ for every $\phi$, hence $he^{u_0/2}=0$ on $\Gamma$, against $\beta_0>0$.

Let $\psi\in E$ with $\ell_2(\psi)>0$. If $\varphi\in E$ and $\ell_2(\varphi)=0$, then $\ell_2(\pm\varphi+\varepsilon\psi)>0$ for $\varepsilon>0$, hence $\pm\ell_1(\varphi)+\varepsilon\ell_1(\psi)\ge0$, and letting $\varepsilon\to0$ we get $\ell_1(\varphi)=0$. Thus $\ell_1=\mu\ell_2$ on $E$, with $\mu=\ell_1(\psi)/\ell_2(\psi)\ge0$. Both forms are $G$-invariant, so $\ell_1=\mu\ell_2$ on $\Hb(\So)$ by Lemma~\ref{lem:symm}. Explicitly,
\[
\int_{\So}\nabla u_0\cdot\nabla\varphi\dA=a\int_{\So}Ke^{u_0}\varphi\dA+b\int_\Gamma he^{u_0/2}\varphi\ds\qquad\text{for }\varphi\in\Hb(\So),
\]
where $a=2C_0^2+8\pi\mu$ and $b=2C_0+\mu\beta_0$. Since $\alpha_0=-\beta_0^2/(8\pi)$, we have $a\alpha_0+b\beta_0=4\pi$, and, as in the proof of Proposition~\ref{prop:meanfield}, $u_0$ is a smooth solution of
\[
-\Delta u_0+2=aKe^{u_0}\ \text{ in }\So,\qquad \partial_\nu u_0=bhe^{u_0/2}\ \text{ on }\Gamma .
\]
Since $a>0$, the function $v=u_0+\log(a/2)$ is a $G$-invariant solution of $(P_{K,th})$ with
\[
t=\frac b2\sqrt{\frac2a}=\frac{1+\sigma}{\sqrt{1+2\sigma}}\ge1,\qquad \sigma=\frac{\mu\beta_0^2}{8\pi}\ge0 .
\]
Finally, if $t>1$, then $u_0$ lies on the fold, so $\beta_0>0$ and $\alpha_0<0$, and therefore $h$ is positive somewhere and $K$ is negative somewhere.
\end{proof}

The following identity adapts \cite[Proposition~2.7]{JLMR22} to the hemisphere (see also \cite{Ha90}). We give a proof based on the conformal invariance of the energy \eqref{eq:I}.

\begin{lemma}\label{lem:KW}
Let $g=e^{u}g_0$ be a smooth metric on $\So$ with Gaussian curvature $K$, and let $h$ be the geodesic curvature of $\Gamma$ with respect to $g$. Then
\begin{equation}\label{eq:KW}
\int_{\So} X(K)\,dA_g+2\int_\Gamma X(h)\,ds_g=0
\end{equation}
for every conformal vector field $X$ on $(\Sph^2,g_0)$ that is tangent to $\Gamma$ along $\Gamma$.
\end{lemma}

\begin{proof}
For $\psi\in\Conf(\So,g_0)$ write $\psi^*g_0=e^{w_\psi}g_0$. The area and length Jacobians of $\psi$ are $e^{w_\psi}$ and $e^{w_\psi/2}$, so the function $T_\psi u=u\circ\psi+w_\psi$, which satisfies $e^{T_\psi u}g_0=\psi^*(e^{u}g_0)$, verifies
\[
\int_{\So}Ke^{T_\psi u}\dA=\int_{\So}(K\circ\psi^{-1})e^{u}\dA,\qquad\int_\Gamma he^{T_\psi u/2}\ds=\int_\Gamma(h\circ\psi^{-1})e^{u/2}\ds .
\]
The function $w=w_\psi$ solves $-\Delta w+2=2e^{w}$ in $\So$ and $\partial_\nu w=0$ on $\Gamma$, so an integration by parts gives
\[
\int_{\So}\nabla(u\circ\psi)\cdot\nabla w\dA=2\int_{\So}u\dA-2\int_{\So}u\circ\psi\dA .
\]
Since the Dirichlet integral is conformally invariant, it follows that
\[
Q(T_\psi u)=Q(u)+Q(w_\psi).
\]

Let $\phi_t$ be the flow of $X$. Since $X$ is tangent to $\Gamma$, $\phi_t\in\Conf(\So,g_0)$, and $w_t=w_{\phi_t}$ satisfies $w_0=0$ and $\partial_tw_t|_{t=0}=\dv X$. As $dI_{K,h}(u)=0$ and $t\mapsto T_{\phi_t}u$ is a smooth curve through $u$,
\[
\begin{aligned}0&=\frac{d}{dt}\Big|_{t=0}\Big(Q(u)+Q(w_t)-2\int_{\So}(K\circ\phi_{-t})e^{u}\dA-4\int_\Gamma(h\circ\phi_{-t})e^{u/2}\ds\Big)\\&=2\int_{\So}X(K)e^{u}\dA+4\int_\Gamma X(h)e^{u/2}\ds,\end{aligned}
\]
because $\frac{d}{dt}Q(w_t)|_{t=0}=2\int_{\So}\dv X=2\int_\Gamma\langle X,\nu\rangle=0$.
\end{proof}

\begin{corollary}\label{cor:sharp}
Let $f_1,f_2\in C^\infty([-1,1])$ be non-decreasing and not both constant. Then there is no conformal metric on $\So$ with Gaussian curvature $f_1(x_1)$ for which the geodesic curvature of $\Gamma$ is $f_2(x_1)$.
\end{corollary}

\begin{proof}
Let $X=\nabla x_1$ be the gradient on $(\Sph^2,g_0)$ of the coordinate function $x_1$. Since $\nabla^2x_1=-x_1g_0$, $X$ is conformal, and along $\Gamma$ it is tangent to $\Gamma$, because $\langle X,e_3\rangle=-x_1x_3=0$ there. As $|\nabla x_1|^2=1-x_1^2$, we have
\[
X(K)=f_1'(x_1)(1-x_1^2)\ge0,\qquad X(h)=f_2'(x_1)(1-x_1^2)\ge0,
\]
and at least one of them is positive on a non-empty open set, so the left-hand side of \eqref{eq:KW} would be positive.
\end{proof}

For $K\equiv-1$ and $h=3+x_1$, Corollary~\ref{cor:sharp} is \cite[Remark~1.2]{LSRSR26}. For $f_2\equiv0$, Corollary~\ref{cor:sharp} is the reflected form of the Kazdan--Warner obstruction for $K=f_1(x_1)$ on $\Sph^2$.

%=================================================================
\section{Total curvature of the solutions}\label{sec:branches}
%=================================================================

In this section we compare the solutions obtained by minimization with the other solutions of \eqref{eq:P}. For a solution $v$ of \eqref{eq:P} we write $\alpha_v=\int_{\So}Ke^{v}\dA$ and $\beta_v=\int_\Gamma he^{v/2}\ds$, which are the total Gaussian curvature of $e^{v}g_0$ and the total geodesic curvature of $\Gamma$, and $\alpha_v+\beta_v=2\pi$ by \eqref{eq:GB}. Consequently, $\beta_v^2+8\pi\alpha_v=(2\pi+\alpha_v)^2$.

\begin{proposition}\label{prop:branches}
Let $v$ be a solution of \eqref{eq:P}. Then  the following conditions are equivalent:
\begin{enumerate}[(i)]
\item $\alpha_v>-2\pi$;
\item $s=1$ is a non-degenerate local maximum of $s\mapsto I_{K,h}(v+2\log s)$;
\item $v=u+2\log C(\alpha(u),\beta(u))$ for a critical point $u\in\mathcal U$ of $J$.
\end{enumerate}
If $\alpha_v<-2\pi$, then $s=1$ is a non-degenerate local minimum of $s\mapsto I_{K,h}(v+2\log s)$.
\end{proposition}

\begin{proof}
 The function
\[
\phi(s)=I_{K,h}(v+2\log s)=Q(v)+8\pi\log s-2\alpha_vs^2-4\beta_vs
\]
satisfies
\[
\phi'(1)=8\pi-4\alpha_v-4\beta_v=0,\qquad \phi''(1)=-8\pi-4\alpha_v ,
\]
which gives the equivalence of (i) and (ii) and the last assertion.

Assume (i), and let $u=v-\bar v$, with $\bar v=\frac1{2\pi}\int_{\So}v\dA$. Then $D(\alpha_v,\beta_v)=|2\pi+\alpha_v|+\beta_v=4\pi$, so $(\alpha_v,\beta_v)\in\mathcal O$ and $C(\alpha_v,\beta_v)=1$. Since $\alpha(u)=e^{-\bar v}\alpha_v$ and $\beta(u)=e^{-\bar v/2}\beta_v$, we get $u\in\mathcal U$ and $C(\alpha(u),\beta(u))=e^{\bar v/2}$, so $v=u+2\log C(\alpha(u),\beta(u))$. By Lemma~\ref{lem:F}(ii), for $\varphi\in\Hb(\So)$,
\[
dJ(u)[\varphi]=\int_{\So}\nabla v\cdot\nabla\varphi\dA-2\int_{\So}Ke^{v}\varphi\dA-2\int_\Gamma he^{v/2}\varphi\ds ,
\]
which vanishes because $v$ solves \eqref{eq:P} and $\int_{\So}\varphi\dA=0$.

Conversely, if (iii) holds, then $C(\alpha_v,\beta_v)=1$ by homogeneity, that is, $\sqrt{q_v}=4\pi-\beta_v=2\pi+\alpha_v$, where $q_v=\beta_v^2+8\pi\alpha_v>0$ because $(\alpha_v,\beta_v)\in\mathcal O$. Hence $\alpha_v>-2\pi$.
\end{proof}

Thus the critical points of $J$ only give solutions with $\alpha_v>-2\pi$, and $q=0$ corresponds to $\alpha_v=-2\pi$. The solutions with $\alpha_v<-2\pi$ are governed by the other root of \eqref{eq:roots}. Keeping the notation $q=\beta^2+8\pi\alpha$, set
\[
D_-=\beta-\sqrt q,\qquad \mathcal O_-=\{(\alpha,\beta)\colon q>0,\ D_->0\}=\Big\{\beta>0,\ -\frac{\beta^2}{8\pi}<\alpha<0\Big\},
\]
and, on $\mathcal O_-$ and on $\mathcal U_-=\{u\in\Hb(\So)\colon(\alpha(u),\beta(u))\in\mathcal O_-\}$,
\[
\begin{gathered}
F_-(\alpha,\beta)=8\pi\Big(\log D_-+\frac{\beta}{D_-}\Big),\qquad C_-(\alpha,\beta)=\frac{4\pi}{D_-},\\[3pt]
J_-(u)=\frac12\int_{\So}|\nabla u|^2\dA-F_-\big(\alpha(u),\beta(u)\big).
\end{gathered}
\]
Since $\partial_\alpha D_-=-4\pi/\sqrt q$, $\partial_\beta D_-=-D_-/\sqrt q$ and $D_--\beta=-\sqrt q$, the computation in Lemma~\ref{lem:F}(ii) gives
\begin{equation}\label{eq:Fminus}
\partial_\alpha F_-=2C_-^2,\qquad \partial_\beta F_-=4C_-,\qquad C_-^2\alpha+C_-\beta=2\pi ,
\end{equation}
and $\mathcal O_-$ is invariant under $(\alpha,\beta)\mapsto(\lambda^2\alpha,\lambda\beta)$ with $C_-(\lambda^2\alpha,\lambda\beta)=C_-(\alpha,\beta)/\lambda$. By \eqref{eq:Fminus}, Proposition~\ref{prop:meanfield} holds with $J,\mathcal U,C$ replaced by $J_-,\mathcal U_-,C_-$, with the same proof.

\begin{proposition}\label{prop:Jminus}
Let $v$ be a solution of \eqref{eq:P}. Then $\alpha_v<-2\pi$ if and only if $v=u+2\log C_-(\alpha(u),\beta(u))$ for a critical point $u\in\mathcal U_-$ of $J_-$. Consequently, every solution of \eqref{eq:P} with $\alpha_v\neq-2\pi$ arises in this way from a critical point of exactly one of $J$ and $J_-$.
\end{proposition}

\begin{proof}
If $\alpha_v<-2\pi$, then $\sqrt{q_v}=-(2\pi+\alpha_v)>0$ and $\beta_v=2\pi-\alpha_v>0$, so $D_-(\alpha_v,\beta_v)=\beta_v-\sqrt{q_v}=4\pi$, that is, $(\alpha_v,\beta_v)\in\mathcal O_-$ and $C_-(\alpha_v,\beta_v)=1$. The proof of Proposition~\ref{prop:branches} now applies with $C$ and $J$ replaced by $C_-$ and $J_-$: $u=v-\bar v$ lies in $\mathcal U_-$, $C_-(\alpha(u),\beta(u))=e^{\bar v/2}$ and $dJ_-(u)=0$.

Conversely, if $u\in\mathcal U_-$ is a critical point of $J_-$ and $v=u+2\log C_-(\alpha(u),\beta(u))$, then $v$ solves \eqref{eq:P} and $C_-(\alpha_v,\beta_v)=1$ by homogeneity, so $\sqrt{q_v}=\beta_v-4\pi=-2\pi-\alpha_v>0$. The last assertion follows from Proposition~\ref{prop:branches}.
\end{proof}

\begin{remark}\label{rem:Jminus}
Unlike $J$, the functional $J_-$ need not be bounded from below. Assume that $K$ changes sign and that $h$ is positive somewhere. Adding to a $G$-invariant function with $\beta>0$ invariant bumps supported in the interior, where $K>0$ or $K<0$, we find smooth $u_0,u_1\in E$ with $\beta(u_i)>0$ and $\alpha(u_0)<0<\alpha(u_1)$. For $\theta\in[0,1]$ let $u_\theta$ be the function
\[
2\log\big((1-\theta)e^{u_0/2}+\theta e^{u_1/2}\big)
\]
minus its mean, and let $\theta_*$ be the first zero of $\theta\mapsto\alpha(u_\theta)$. Then $\beta(u_\theta)$ is bounded away from $0$ on $[0,\theta_*]$, and $u_\theta\in\mathcal U_-$ for $\theta<\theta_*$ close to $\theta_*$. As $\theta\to\theta_*$ we have $D_-\to0$, and the term $\beta/D_-$ dominates $\log D_-$. Hence $J_-(u_\theta)\to-\infty$.

On the other hand, if $K<0$ and $\max_\Gamma h/\sqrt{|K|}<1/\sqrt2$, then $J_-$ is bounded from below on $\mathcal U_-\cap E$. Indeed, on $\mathcal O_-$ we have
\[
D_-\le\sqrt{8\pi|\alpha|},\qquad \frac{\beta}{D_-}\le\frac{\beta^2}{4\pi|\alpha|} .
\]
Let $d=\max_\Gamma h_+/\sqrt{|K|}$ and $\varepsilon>0$. For $u\in\mathcal U_-\cap E$, Proposition~\ref{prop:improved} and \cite[Proposition~4.1]{BLS25} applied to $h_+$ give, respectively,
\[
\log A(u)\le\frac{1+\varepsilon}{16\pi}\int_{\So}|\nabla u|^2\dA+C,\qquad \beta(u)^2\le|\alpha(u)|\Big(\frac{d^2+\varepsilon}4\int_{\So}|\nabla u|^2\dA+C\Big).
\]
Since $|\alpha(u)|\le\|K\|_\infty A(u)$, we obtain
\[
J_-(u)\ge\Big(\frac14-\frac{d^2}2-\frac{3\varepsilon}4\Big)\int_{\So}|\nabla u|^2\dA-C ,
\]
and the coefficient is positive for $\varepsilon$ small because $d<1/\sqrt2$.
\end{remark}

The case of constant curvatures shows that the minimizing sequences may reach the fold even when $(K,h)$ can be prescribed. When $u_0$ lies on the fold, the solution $v=u_0+\log(a/2)$ of $(P_{K,th})$ in the proof of Theorem~\ref{thm:rescaled} has total curvature
\[
\alpha_v=\frac a2\,\alpha_0=-\frac{\beta_0^2}{16\pi}\Big(\frac{32\pi^2}{\beta_0^2}+8\pi\mu\Big)=-2\pi(1+2\sigma),
\]
so that $t>1$ if and only if $\alpha_v<-2\pi$.

\begin{lemma}\label{lem:hypdisk}
Let $c\in\R$ and let $v$ be a solution of $(P_{-1,c})$. Then $c>1$, and $(\So,e^{v}g_0)$ is isometric to a closed geodesic disk of radius $r$ of the hyperbolic plane $\mathbb H^2$, with $\coth r=c$. In particular, $\alpha_v=-2\pi(\cosh r-1)$, and the length of $\Gamma$ is $2\pi\sinh r$.
\end{lemma}

\begin{proof}
In the coordinate $z=S(x)$, the metric $g=e^{v}g_0$ is $e^{w}|dz|^2$ with $w\in C^\infty(\overline\D)$ and $\Delta w=2e^{w}$. By Liouville's theorem there is a local isometry
\[
f\colon(\So,g)\to\mathbb H^2=(\D,g_{\mathbb H}),
\]
holomorphic in $z$ in the interior of $\So$, whose Schwarzian derivative is $T=w_{zz}-\frac12w_z^2$. The function $T$ belongs to $C^\infty(\overline\D)$, and $f$ is the quotient of two solutions of $y''+\frac12Ty=0$. Since $g$ has finite diameter, the image of $f$ is relatively compact in $\D$. Hence $f$ is smooth up to $\Gamma$.

The closed curve $f|_\Gamma$ has constant geodesic curvature $c$. In $\mathbb H^2$ the complete curves of constant geodesic curvature $c$ are circles if $|c|>1$ and are not closed if $|c|\le1$. Hence $|c|>1$ and $f|_\Gamma$ covers $m\ge1$ times a circle $\mathcal C$ of radius $r$ with $\coth r=|c|$. By the Gauss--Bonnet formula,
\[
c\,L=2\pi+\operatorname{Area}(\So,g)>0,
\]
where $L$ is the length of $\Gamma$, so $c>1$.

It remains to show that $f$ is injective. For $y\in\mathbb H^2\setminus\mathcal C$, the number of preimages of $y$ under the orientation preserving local diffeomorphism $f$ equals the winding number of $f|_\Gamma$ around $y$, which is $0$ outside $\mathcal C$ and $m$ inside. Since $f$ is open, no interior point is mapped onto $\mathcal C$. Hence $f$ maps the interior of $\So$ into the open disk $\mathcal B$ bounded by $\mathcal C$, and it is a proper local diffeomorphism onto $\mathcal B$, that is, a covering map. Since $\mathcal B$ is simply connected, $m=1$ and $f$ is an isometry onto $\overline{\mathcal B}$.

The area and the length of a geodesic disk of radius $r$ are $2\pi(\cosh r-1)$ and $2\pi\sinh r$.
\end{proof}

For $K\equiv-1$, Lemma~\ref{lem:hypdisk} gives in particular the non-existence of solutions for $c\le1$, a special case of \cite[Theorem~1.2]{LSRSR25}, where this is proved for $K\le-c_0^2$ and $h\le c_0$. Conversely, by Lemma~\ref{lem:uniformization}, every geodesic disk with $\coth r=c>1$ gives a solution of $(P_{-1,c})$.

\begin{proposition}\label{prop:hyperbolic}
Let $K\equiv-1$ and $h\equiv c$ with $0<c<2/\sqrt3$. Then the limit $u_0$ of the minimizing sequences lies on the fold, and $u_0$ plus a suitable constant solves $(P_{-1,tc})$, where
\[
t=\frac{4-c^2}{2\sqrt2\,c\sqrt{2-c^2}}>1 .
\]
If $1<c<2/\sqrt3$, the problem $(P_{-1,c})$ has solutions, and all of them satisfy $\alpha_v<-2\pi$.
\end{proposition}

\begin{proof}
The data are invariant under $O(2)$ and $h$ is positive, so Lemma~\ref{lem:dichotomy} applies. If $u_0$ did not lie on the fold, the proof of Theorem~\ref{thm:main} would give a solution $v$ of $(P_{-1,c})$ with $\alpha_v>-2\pi$ (Proposition~\ref{prop:branches}). By Lemma~\ref{lem:hypdisk}, $c=\coth r>1$ and $\alpha_v=-2\pi(\cosh r-1)$, so $\cosh r<2$, i.e. $c>2/\sqrt3$, a contradiction.

Hence $u_0$ lies on the fold, and $v=u_0+\log(a/2)$ solves $(P_{-1,tc})$. By Lemma~\ref{lem:hypdisk}, $(\So,e^{v}g_0)$ is a geodesic disk of radius $R$ with $\coth R=tc$, of area $A_R=2\pi(\cosh R-1)$ and perimeter $L_R=2\pi\sinh R$. Since $u_0=v-\log(a/2)$, we have
\[
\alpha_0=-\frac2a\,A_R,\qquad \beta_0=c\sqrt{\frac2a}\,L_R ,
\]
so $q_0=0$ reads $c^2L_R^2=8\pi A_R$, or equivalently, $c^2(\cosh R+1)=4$. Then
\[
\cosh R=\frac4{c^2}-1,\qquad \sinh R=\frac{2\sqrt2\,\sqrt{2-c^2}}{c^2},
\]
and $t=\coth R/c$ is the value in the statement. It is larger than $1$ because $\alpha_v=-2\pi(4/c^2-2)<-2\pi$. The last assertion follows from Lemma~\ref{lem:hypdisk}, since $c<2/\sqrt3$ means $\cosh r>2$.
\end{proof}

\begin{remark}\label{rem:sharp-h}
By Proposition~\ref{prop:hyperbolic}, for $K\equiv-1$ and $h\equiv c$ the minimizing sequences reach the fold for every $c\in(0,2/\sqrt3)$, so a smallness assumption on $h$ does not by itself exclude the fold.

For these data the fold is excluded if $c>2/\sqrt3$: if $u_0$ lay on it, then $v=u_0+\log(a/2)$ would solve $(P_{-1,tc})$ with $\alpha_v\le-2\pi$, and Lemma~\ref{lem:hypdisk}, with $\coth R=tc$, would give $\cosh R\ge2$, whence $c\le tc\le2/\sqrt3$.
\end{remark}

%=================================================================
\section{Radial \texorpdfstring{$K$}{K} and constant \texorpdfstring{$h$}{h}}\label{sec:radial}
%=================================================================

In this section we prove Theorem~\ref{thm:radial}. We work on $\overline\D$ with the Euclidean metric, for which $K_{\tilde g}=0$ and $h_{\tilde g}=1$, so that we look for a radial solution of
\begin{equation}\label{eq:radialP}
-\Delta u=2Ke^{u}\ \text{ in }\D,\qquad \partial_\nu u+2=2ce^{u/2}\ \text{ on }\partial\D .
\end{equation}
We extend $k$ to a smooth function on $[0,2]$ with $k<0$ on $(\rho_0,2]$, and we let $L=\max_{[0,2]}|k|$ and $\lambda=\sqrt{-k(1)}>0$. For $a\in\R$ let $u_a$ be the solution of
\[
u''+\frac{u'}{\rho}=-2k(\rho)e^{u},\qquad u(0)=a,\quad u'(0)=0,
\]
defined on its maximal interval $[0,R_a)$ in $[0,2)$, and let $w_a=\rho u_a'$, so that
\begin{equation}\label{eq:w}
w_a'=-2\rho k e^{u_a},\qquad w_a(0)=0 .
\end{equation}
The function $z\mapsto u_a(|z|)$ is a smooth solution of $-\Delta u=2Ke^{u}$ on $\{|z|<R_a\}$, and every radial solution of \eqref{eq:radialP} is of this form. Let
\[
\mathcal A=\{a\in\R\colon R_a>1\},
\]
which is open by the continuous dependence of solutions on initial data.

For $a\in\mathcal A$ and $0<\rho\le1$, the geodesic curvature of the circle $\{|z|=\rho\}$ in the metric $g_a=e^{u_a}|dz|^2$ is
\[
\kappa_a(\rho)=\Big(\frac1\rho+\frac{u_a'(\rho)}2\Big)e^{-u_a(\rho)/2}=\frac{1+w_a(\rho)/2}{\rho\,e^{u_a(\rho)/2}},
\]
and $u_a$ solves \eqref{eq:radialP} if and only if $\kappa_a(1)=c$.

Let $r$ be the $g_a$-distance to the origin along a radius, so that $dr=e^{u_a/2}d\rho$, and let $f=\rho e^{u_a/2}$. Then, by \eqref{eq:w},
\[
\frac{df}{dr}=1+\frac{w_a}2,\qquad \frac{d^2f}{dr^2}=-kf ,
\]
so $\kappa_a=f^{-1}df/dr$ satisfies the Riccati equation
\begin{equation}\label{eq:riccati}
\frac{d\kappa_a}{dr}=-k-\kappa_a^2 .
\end{equation}

\begin{lemma}\label{lem:ends}
There are $a_-<a_+$ such that $(-\infty,a_-]\cup[a_+,\infty)\subset\mathcal A$. Moreover, $\kappa_a(1)\to+\infty$ as $a\to-\infty$ and $\kappa_a(1)\to-\infty$ as $a\to+\infty$.
\end{lemma}

\begin{proof}
Let $a$ satisfy $2Le^{a+1}<1$. As long as $u_a\le a+1$ on $[0,\rho]$, \eqref{eq:w} gives
\[
|w_a|\le Le^{a+1}\rho^2,\qquad |u_a'|\le Le^{a+1}\rho,\qquad |u_a-a|\le2Le^{a+1}<1 .
\]
By continuity, $u_a\le a+1$ on $[0,R_a)$, so $R_a=2$ and
\[
\kappa_a(1)\ge\Big(1-\frac{Le^{a+1}}2\Big)e^{-(a+1)/2},
\]
which tends to $+\infty$ as $a\to-\infty$.

Now let $a\to+\infty$ and set $\varepsilon=e^{-a/2}$, $U(s)=u_a(\varepsilon s)+2\log\varepsilon$. Then
\[
U''+\frac{U'}s=-2k(\varepsilon s)e^{U},\qquad U(0)=0,\quad U'(0)=0 .
\]
As $\varepsilon\to0$, $U$ converges in $C^1([0,S])$, for every $S>0$, to the solution
\[
U_\infty(s)=-2\log\Big(1+\frac{k(0)s^2}4\Big)
\]
of the limit problem. Since $sU_\infty'(s)\to-4$ as $s\to\infty$, we may fix $S$ with $SU_\infty'(S)<-7/2$. Then, for $a$ large, $\varepsilon S<\rho_0$ and
\[
w_a(\varepsilon S)=SU'(S)\le-3,\qquad u_a(\varepsilon S)\le U_\infty(S)+1+a .
\]

On $[0,\rho_0]$, $k\ge0$, so $w_a$ is non-increasing and $u_a\le a$ there. In particular $R_a>\rho_0$, and $w_a\le-3$ on $[\varepsilon S,\rho_0]$. Hence
\[
u_a(\rho_0)\le u_a(\varepsilon S)-3\log\frac{\rho_0}{\varepsilon S}\le C_S-\frac a2 ,
\]
with $C_S$ independent of $a$.

On $[\rho_0,R_a)$, as long as $w_a\le-5/2$, $u_a$ is decreasing, so $u_a\le u_a(\rho_0)$ and, by \eqref{eq:w},
\[
w_a\le-3+8Le^{u_a(\rho_0)} .
\]
For $a$ large, $8Le^{u_a(\rho_0)}<1/2$, so by continuity $w_a\le-5/2$ and $u_a\le u_a(\rho_0)$ on $[\rho_0,R_a)$, which gives $R_a=2$. Finally
\[
\kappa_a(1)\le-\frac14e^{-u_a(1)/2}\le-\frac14e^{-u_a(\rho_0)/2}\to-\infty . \qedhere
\]
\end{proof}

\begin{lemma}\label{lem:blowup}
\begin{enumerate}[(i)]
\item If $R_a<2$, then $R_a>\rho_0$ and $u_a(\rho)\to+\infty$ as $\rho\to R_a$.
\item Let $\rho_1\in(\rho_0,2)$ and $m>0$ with $k\le-m$ on $[\rho_1,2]$, and let
\[
\theta(\rho_1,m)=\sqrt{\frac{2}{\rho_1m}}+\frac{2}{\rho_1}\sqrt{\frac2m}.
\]
 If $R_a>\rho_1$, $w_a(\rho_1)\ge0$, $u_a(\rho_1)\ge M$ and $\rho_1+\theta(\rho_1,m)e^{-M/2}<2$, then
\[
R_a\le\rho_1+\theta(\rho_1,m)e^{-M/2}.
\]
\end{enumerate}
\end{lemma}

\begin{proof}
(i) As in the proof of Lemma~\ref{lem:ends}, $u_a\le a$ on $[0,\min\{\rho_0,R_a\})$, so $R_a>\rho_0$. On $(\rho_0,R_a)$, $w_a$ is increasing, so $u_a$ is monotone near $R_a$. If $u_a$ were bounded above near $R_a$, then $w_a$ and $u_a'$ would be bounded, $u_a$ would be bounded, and the solution could be continued. Hence $u_a\to+\infty$.

(ii) Write $\theta=\theta(\rho_1,m)$. Since the bound decreases with $M$, we may assume that $M=u_a(\rho_1)$. On $[\rho_1,R_a)$ we have $w_a'\ge2\rho_1me^{u_a}>0$, so $w_a>0$ on $(\rho_1,R_a)$, $u_a$ is increasing and $u_a\ge M$. Integrating twice,
\[
\begin{aligned}
w_a(\rho)&\ge2\rho_1me^{M}(\rho-\rho_1),\\
u_a'(\rho)=\frac{w_a(\rho)}\rho&\ge\rho_1me^{M}(\rho-\rho_1),\\
u_a(\rho)&\ge M+\frac12\rho_1me^{M}(\rho-\rho_1)^2 .
\end{aligned}
\]
Thus $u_a\ge M+1$ on $[\rho_1+\tau,R_a)$, where $\tau=(2/(\rho_1m))^{1/2}e^{-M/2}$.

Moreover,
\[
(w_a^2)'=4\rho^2|k|e^{u_a}u_a'\ge4\rho_1^2m(e^{u_a})',
\]
so on $[\rho_1+\tau,R_a)$
\[
w_a^2\ge4\rho_1^2m(e^{u_a}-e^{M})\ge2\rho_1^2me^{u_a} .
\]
Hence $u_a'\ge w_a/2\ge\gamma e^{u_a/2}$ there, with $\gamma=\rho_1\sqrt{m/2}$, that is, $(e^{-u_a/2})'\le-\gamma/2$. Since $e^{-u_a/2}>0$ and $e^{-u_a(\rho_1+\tau)/2}\le e^{-M/2}$, we get
\[
R_a\le\rho_1+\tau+\frac2\gamma\,e^{-M/2}=\rho_1+\theta e^{-M/2}. \qedhere
\]
\end{proof}

\begin{lemma}\label{lem:riccati}
Let $\lambda>0$, $0<\eta<\lambda^2$ and $\lambda_\pm=\sqrt{\lambda^2\pm\eta}$. If $\kappa\in C^1([0,T])$ satisfies $\kappa'=-\tilde k(r)-\kappa^2$ with $|\tilde k+\lambda^2|\le\eta$ and $\kappa(0)\ge0$, then
\[
\lambda_-\tanh(\lambda_-T)\le\kappa(T)\le\lambda_+\coth(\lambda_+T).
\]
\end{lemma}

\begin{proof}
We have $\lambda_-^2-\kappa^2\le\kappa'\le\lambda_+^2-\kappa^2$. The function $y=\lambda_-\tanh(\lambda_-r)$ solves $y'=\lambda_-^2-y^2$ with $y(0)=0\le\kappa(0)$, and $z=\lambda_+\coth(\lambda_+r)$ solves $z'=\lambda_+^2-z^2$ on $(0,T]$ with $z(r)\to+\infty$ as $r\to0$. The comparison principle for first order equations gives $y\le\kappa\le z$ on $(0,T]$.
\end{proof}

\begin{lemma}\label{lem:edge}
Let $a_*\in\partial\mathcal A$. Then $R_{a_*}=1$, and $\kappa_a(1)\to\lambda$ and $u_a(1)\to+\infty$ as $a\to a_*$ with $a\in\mathcal A$.
\end{lemma}

\begin{proof}
Since $\mathcal A$ is open, $a_*\notin\mathcal A$, so $R_{a_*}\le1$, and $\rho_*=R_{a_*}>\rho_0$ by Lemma~\ref{lem:blowup}(i).

Suppose that $\rho_*<1$. Fix $\rho_1\in(\rho_0,\rho_*)$, let $m=-\max_{[\rho_1,2]}k>0$, and let $\theta=\theta(\rho_1,m)$ be as in Lemma~\ref{lem:blowup}(ii). Since $w_{a_*}$ is increasing on $(\rho_0,\rho_*)$ and $u_{a_*}\to+\infty$, there is $\rho_2\in[\rho_1,\rho_*)$ with
\[
w_{a_*}(\rho_2)>0,\qquad \rho_2+\theta e^{-(u_{a_*}(\rho_2)-1)/2}<1 .
\]
For $a\in\mathcal A$ close to $a_*$, the continuous dependence on $[0,\rho_2]$ gives $w_a(\rho_2)>0$ and $u_a(\rho_2)\ge u_{a_*}(\rho_2)-1$. Lemma~\ref{lem:blowup}(ii), applied with $\rho_2$ in place of $\rho_1$ and with $\theta(\rho_2,m)\le\theta$, gives $R_a<1$, a contradiction. Hence $\rho_*=1$.

Let $\eta\in(0,\lambda^2)$ and choose $\rho_1\in(\rho_0,1)$ such that $|k+\lambda^2|\le\eta$ on $[\rho_1,1]$ and $w_{a_*}>0$ on $[\rho_1,1)$. We first show that
\begin{equation}\label{eq:infinite}
\int_{\rho_1}^1e^{u_{a_*}/2}\,d\rho=+\infty .
\end{equation}
Near $\rho=1$ we have
\[
(w_{a_*}^2)'=4\rho^2|k|e^{u_{a_*}}u_{a_*}'\le4L(e^{u_{a_*}})',
\]
so $w_{a_*}^2\le5Le^{u_{a_*}}$ for $\rho$ close to $1$. Hence $u_{a_*}'\le\gamma'e^{u_{a_*}/2}$ with $\gamma'=\sqrt{5L}/\rho_1$, that is, $(e^{-u_{a_*}/2})'\ge-\gamma'/2$. Integrating on $[\rho,1)$ we obtain
\[
e^{u_{a_*}(\rho)/2}\ge\frac2{\gamma'(1-\rho)} ,
\]
which gives \eqref{eq:infinite}.

For $a\in\mathcal A$ close to $a_*$ we have $w_a(\rho_1)>0$, so $\kappa_a(\rho_1)>0$. Let $T_a=\int_{\rho_1}^1e^{u_a/2}\,d\rho$ be the $g_a$-length of the arc of a radius between $\{|z|=\rho_1\}$ and $\partial\D$. For every $\rho_3\in(\rho_1,1)$,
\[
T_a\ge\int_{\rho_1}^{\rho_3}e^{u_a/2}\,d\rho\longrightarrow\int_{\rho_1}^{\rho_3}e^{u_{a_*}/2}\,d\rho\qquad\text{as }a\to a_* ,
\]
so $T_a\to+\infty$ by \eqref{eq:infinite}. By \eqref{eq:riccati} and Lemma~\ref{lem:riccati}, applied on this arc,
\[
\lambda_-\tanh(\lambda_-T_a)\le\kappa_a(1)\le\lambda_+\coth(\lambda_+T_a).
\]
Letting $a\to a_*$ and then $\eta\to0$ we obtain $\kappa_a(1)\to\lambda$.

Finally, $k<0$ on $[\rho_1,1]$ and $w_a(\rho_1)>0$ give $w_a>0$ on $[\rho_1,1]$, so $u_a$ is increasing there and $T_a\le(1-\rho_1)e^{u_a(1)/2}$, whence $u_a(1)\to+\infty$.
\end{proof}

\begin{proof}[Proof of Theorem~\ref{thm:radial}]
The function $\Xi(a)=\kappa_a(1)$ is continuous on $\mathcal A$. If $\mathcal A=\R$, then Lemma~\ref{lem:ends} and the intermediate value theorem give $a$ with $\Xi(a)=c$.

Otherwise $\R\setminus\mathcal A$ is a non-empty compact subset of $(a_-,a_+)$. Let $a_1$ and $a_2$ be its minimum and its maximum, which belong to $\partial\mathcal A$. If $c<\lambda$, we consider the interval $(a_2,\infty)\subset\mathcal A$. By Lemmas~\ref{lem:ends} and~\ref{lem:edge},
\[
\lim_{a\to a_2}\Xi(a)=\lambda,\qquad \lim_{a\to+\infty}\Xi(a)=-\infty ,
\]
so $\Xi(a)=c$ for some $a>a_2$. If $c>\lambda$, the same argument on $(-\infty,a_1)$ gives $a<a_1$ with $\Xi(a)=c$.

In all cases $u_a$ is a smooth radial solution of \eqref{eq:radialP}, and $g=e^{u_a}|dz|^2$ is the metric sought.
\end{proof}

 The value $c=\lambda$ cannot be added to Theorem~\ref{thm:radial} in general.  Let $k_1(|z|)$ be a smooth radial function on $\R^2$ that satisfies the hypotheses of Theorem~\ref{thm:radial} on $\overline\D$, with $k_1=-1$ on $[1,\infty)$, and let $k_s(\rho)=k_1(\rho/s)$, $0<s<1$.

\begin{proposition}\label{prop:exceptional}
For $s$ small, there is no radial metric conformal to $|dz|^2$ on $\overline\D$ with Gaussian curvature $k_s$ for which $\partial\D$ has geodesic curvature $1$.
\end{proposition}

\begin{proof}
Let $e^{u}|dz|^2$ be such a metric, $w=\rho u'$ and $f=\rho e^{u/2}$. On $[s,1]$ we have $d^2f/dr^2=f$ and $df/dr=1+w/2$, so $(df/dr)^2-f^2$ is constant. It vanishes at $\rho=1$, and $f>0$, hence $df/dr=f$, that is, $df/d\rho=f^2/\rho$. Therefore
\[
\frac1{f(1)}=\frac1{f(s)}-\log\frac1s,\qquad\text{and}\qquad f(s)<\frac1{\log(1/s)} .
\]

The function $U(\sigma)=u(s\sigma)+2\log s$ satisfies
\[
U''+\frac{U'}\sigma=-2k_1e^{U}\ \text{ on }[0,1],\qquad U'(0)=0,\qquad e^{U(1)/2}=f(s)=1+\frac{U'(1)}2 .
\]
Suppose that there are such metrics for a sequence $s\to0$. Then $U(1)\to-\infty$ and $U'(1)\to-2$. Let $b=U(0)$. By the proof of Lemma~\ref{lem:ends}, $U'(1)\to0$ if $b\to-\infty$ and $U'(1)\le-5/2$ if $b\to+\infty$, so $b$ is bounded.

Moreover, $\sigma U'$ vanishes at $0$, is non-increasing and then non-decreasing, and is negative at $\sigma=1$. Hence $U'\le0$ and $U\le b$ on $[0,1]$. It follows that $\sigma|U'|\le C\sigma^2$ and that $U(1)\ge b-C/2$, a contradiction.
\end{proof}

The radial family also exhibits the two kinds of solutions of Proposition~\ref{prop:branches} and shows that the degenerate case is attained.

\begin{proposition}\label{prop:radialbranches}
For $a\in\mathcal A$ let $g_a=e^{u_a}|dz|^2$ and let $\alpha_a=\int_{\D}K\,dA_{g_a}$ be its total Gaussian curvature. Then
\[
\alpha_a=-\pi\,w_a(1)=-\pi\,u_a'(1).
\]
  Moreover, $\alpha_a\to0$ as $a\to-\infty$, $\alpha_a\ge\frac52\pi$ for $a$ large, and $\alpha_a\to-\infty$ as $a\to a_*$ for every $a_*\in\partial\mathcal A$. In particular, if $\mathcal A\neq\R$ there is $a\in\mathcal A$ with $\alpha_a=-2\pi$.
\end{proposition}

\begin{proof}
By \eqref{eq:w} and $w_a(0)=0$,
\[
\alpha_a=\int_{\D}Ke^{u_a}=2\pi\int_0^1\rho k(\rho)e^{u_a(\rho)}d\rho=-\pi\int_0^1w_a'(\rho)\,d\rho=-\pi w_a(1),
\]
and $w_a(1)=u_a'(1)$.

In the proof of Lemma~\ref{lem:ends} we obtained $|w_a(1)|\le Le^{a+1}$ for $a\to-\infty$ and $w_a(1)\le-5/2$ for $a$ large. If $a\to a_*\in\partial\mathcal A$, then $\kappa_a(1)\to\lambda>0$ and $u_a(1)\to+\infty$ by Lemma~\ref{lem:edge}, so
\[
w_a(1)=2\big(\kappa_a(1)e^{u_a(1)/2}-1\big)\to+\infty .
\]

The last assertion follows from the intermediate value theorem applied to the continuous function $a\mapsto\alpha_a$ on the interval $(-\infty,a_1)\subset\mathcal A$, where $a_1=\min(\R\setminus\mathcal A)$, since $\alpha_a\to0$ as $a\to-\infty$ and $\alpha_a\to-\infty$ as $a\to a_1$.
\end{proof}

The function $v_a=u_a\circ S-2\log(1+x_3)$ solves $(P_{K\circ S,c})$ with $c=\kappa_a(1)$. By Propositions~\ref{prop:branches} and~\ref{prop:Jminus}, the solutions $v_a$ with $a$ close to $\partial\mathcal A$ are critical points of $J_-$ and not of $J$, while those with $|a|$ large are critical points of $J$. If $\alpha_a=-2\pi$, then $v_a$ is a critical point of neither, and $s=1$ is a degenerate critical point of $s\mapsto I_{K\circ S,c}(v_a+2\log s)$.

%=================================================================
\section{Surfaces with conical singularities and corners}\label{sec:singular}
%=================================================================

We use the setting and the notation of \cite{BRS26}. Let $(\Sigma,g)$ be a compact surface with smooth boundary, let $p_1,\dots,p_n$ be points in the interior of $\Sigma$ and $q_1,\dots,q_m$ points of $\partial\Sigma$, and let $\alpha_i,\beta_j>-1$. The problem of prescribing the Gaussian curvature $K$ and the geodesic curvature $h$ of a conformal metric with a conical singularity of order $\alpha_i$ at $p_i$ and a corner of order $\beta_j$ at $q_j$ reduces, after normalizing $g$ and removing the singularities with the Neumann Green's functions $G_p$ of $(\Sigma,g)$, to
\begin{equation}\label{eq:singular}
\begin{cases}
-\Delta u+\dfrac{4\pi\chi}{|\Sigma|}=2\widetilde Ke^{u} & \text{in }\Sigma,\\[6pt]
\partial_\nu u=2\widetilde he^{u/2} & \text{on }\partial\Sigma,
\end{cases}
\end{equation}
where $\widetilde K=Ke^{-4\pi W}$, $\widetilde h=he^{-2\pi W}$, $W=\sum_i\alpha_iG_{p_i}+\frac12\sum_j\beta_jG_{q_j}$, and
\[
\chi=\chi(\Sigma)+\sum_{i=1}^n\alpha_i+\frac12\sum_{j=1}^m\beta_j,\qquad \tau=\min\Big\{1,\ 2+2\min_i\alpha_i,\ 1+\min_j\beta_j\Big\}
\]
are the singular Euler characteristic and the Trudinger constant, with $\min\emptyset=+\infty$ (see \cite[Section~1]{BRS26}). The surface is subcritical, critical or supercritical according to whether $\chi<\tau$, $\chi=\tau$ or $\chi>\tau$. For a compact group $G$ of isometries of $(\Sigma,g)$ we let $\Fix(G)$ be its set of common fixed points and $k_G=\min\{\#Gx\colon x\in\Sigma\setminus\Fix(G)\}$, and we say that $G$ is admissible if $\Fix(G)\cap\partial\Sigma=\emptyset$, $K$ is $G$-invariant, and $G$ permutes the points $p_i$, and the points $q_j$, preserving their orders. Then $\widetilde K$ is $G$-invariant, and so is $\widetilde h$ if $h$ is, since $G_{\gamma p}\circ\gamma=G_p$.

Theorem~1.2 of \cite{BRS26} gives a solution of \eqref{eq:singular} when $\chi>0$ and $K\ge0$, $K\not\equiv0$, under the conditions (i)--(iii) below, with $h$ also $G$-invariant in (ii) and (iii). The argument of Section~\ref{sec:proof} allows $K$ to change sign.

\begin{theorem}\label{thm:singular}
Assume that $\chi>0$, that $K\in C^\infty(\Sigma)$ is positive somewhere and that one of the following holds:
\begin{enumerate}[(i)]
\item the surface is subcritical;
\item the surface is critical, there is an admissible group $G$, and either $\Fix(G)\cap\{p_1,\dots,p_n\}=\emptyset$ or $\tau<2+2\min_{p_i\in\Fix(G)}\alpha_i$;
\item the surface is supercritical, there is an admissible group $G$, and either $\Fix(G)=\emptyset$ and $\chi<k_G\tau$, or $\chi<\min\{2,\ 2+2\min_{p_i\in\Fix(G)}\alpha_i,\ k_G\tau\}$.
\end{enumerate}
Then for every $\Lambda>0$ there is $\varepsilon>0$ such that \eqref{eq:singular} has a solution for every $h\in C^\infty(\partial\Sigma)$, $G$-invariant in cases \textup{(ii)} and \textup{(iii)}, with $|h|\le\Lambda$ and $h\le\varepsilon$. In these two cases the solution is $G$-invariant.
\end{theorem}

\begin{proof}
Write
\[
\mathcal K(u)=\int_\Sigma\widetilde Ke^{u},\qquad \mathcal H(u)=\int_{\partial\Sigma}\widetilde he^{u/2} .
\]
By \cite[Propositions~2.1 and 2.2]{BRS26}, a solution is obtained from any critical point of
\[
\begin{gathered}J_\chi(u)=\frac12\int_\Sigma|\nabla u|^2-F_\chi\big(\mathcal K(u),\mathcal H(u)\big),\\ F_\chi(\mathcal K,\mathcal H)=8\pi\chi\Big(\log D_\chi+\frac{\mathcal H}{D_\chi}\Big),\qquad D_\chi=\sqrt{\mathcal H^2+8\pi\chi\mathcal K}+\mathcal H,\end{gathered}
\]
on the open set $\mathcal U_\chi$ of $u\in\Hb(\Sigma)$ with $\mathcal H(u)^2+8\pi\chi\mathcal K(u)>0$ and $D_\chi>0$. In case (i) let $X=\Hb(\Sigma)$ and $G=\{\mathrm{id}\}$. In cases (ii) and (iii) let $X$ be the subspace of $G$-invariant functions.

Let $M=\max\{1,\Lambda,\|K\|_\infty^{1/2}\}$. Since $D_\chi$ is non-decreasing in $\mathcal K$ and in $\mathcal H$, its value at $(\mathcal K(u),\mathcal H(u))$ is at most its value for the constant data $K\equiv M^2$, $h\equiv M$, which are positive and $G$-invariant. For these, \cite[Propositions~3.1 and~3.8]{BRS26} give, for every $\delta>0$ and $u\in X$,
\[
\log D_\chi\le\frac{1+\delta}{16\pi\sigma}\int_\Sigma|\nabla u|^2+C_\delta,
\]
where $\sigma=\tau$ in case (i) and, in cases (ii) and (iii),
\[
\sigma=\begin{cases}k_G\tau&\text{if }\Fix(G)=\emptyset,\\[2pt]\min\{2,\ 2+2\min_{p_i\in\Fix(G)}\alpha_i,\ k_G\tau\}&\text{otherwise.}\end{cases}
\]
By the hypotheses, $\chi<\sigma$ in the three cases, since $\chi=\tau\le1$ and $k_G\ge2$ in case (ii). As $\mathcal H/D_\chi\le1$, it follows that
\[
J_\chi(u)\ge\delta_0\int_\Sigma|\nabla u|^2-C_1\qquad\text{on }X\cap\mathcal U_\chi ,
\]
with $\delta_0>0$ and $C_1$ independent of $h$.

As in Lemma~\ref{lem:nonempty}, there is $w\in X$ with $\mathcal K(w)>0$, independent of $h$, and $J_\chi(w)\le m_0$ for $|h|\le\Lambda$. Since $\widetilde K\in L^r(\Sigma)$ and $\widetilde h\in L^r(\partial\Sigma)$ for some $r>1$, Lemma~\ref{lem:compact} holds for $\mathcal K$ and $\mathcal H$ by H\"older's inequality.

A minimizing sequence $(u_n)$ of $J_\chi$ on $X\cap\mathcal U_\chi$ converges weakly to some $u_0\in X$, with $\int|\nabla u_0|^2$ bounded independently of $h$. The logarithmic term excludes $D_\chi(u_n)\to0$. If $u_0$ lay on the boundary of $\mathcal U_\chi$, then $D_\chi(u_n)\to\mathcal H(u_0)>0$ and
\[
m_0\ge\inf_{X\cap\,\mathcal U_\chi}J_\chi\ge-8\pi\chi\big(\log\mathcal H(u_0)+1\big),
\]
so that $\mathcal H(u_0)\ge e^{-1-m_0/(8\pi\chi)}$. On the other hand,
\[
\mathcal H(u_0)\le\varepsilon\int_{\partial\Sigma}e^{-2\pi W}e^{u_0/2}\le\varepsilon B_0 ,
\]
with $B_0$ independent of $h$ by \cite[Lemma~3.3]{BRS26}, which is impossible for $\varepsilon$ small.

Hence $u_0$ minimizes $J_\chi$ on the open subset $X\cap\mathcal U_\chi$ of $X$, and in cases (ii) and (iii) Lemma~\ref{lem:symm}, whose proof applies verbatim to isometries of $(\Sigma,g)$ preserving $\partial\Sigma$, shows that $u_0$ is a critical point of $J_\chi$ on $\Hb(\Sigma)$.
\end{proof}

For $\Sigma$ a disk without singularities, $\chi=\tau=1$, and Theorem~\ref{thm:singular}(ii) recovers Theorem~\ref{thm:main}(b) for groups of isometries. As in Corollary~\ref{cor:large}, under the hypotheses of Theorem~\ref{thm:singular} the data $(sK,h)$ can be prescribed for every $s$ large, for any smooth $h$, $G$-invariant in cases (ii) and (iii).

The subcritical case (i) needs no symmetry and only occurs in the presence of singularities: for a disk with a single conical point of order $\alpha_1\in(-1,0)$ one has $\chi=1+\alpha_1<\tau$, since $\tau=1$ if $\alpha_1\ge-\frac12$ and $\tau=2+2\alpha_1>1+\alpha_1$ otherwise. In this case Theorem~\ref{thm:singular} shows that every $K$ that is positive somewhere is the Gaussian curvature of a conformal metric with that conical singularity for which the boundary has any prescribed geodesic curvature $h$ with small positive part, in particular any $h\le0$. For $h\equiv0$ and $\chi<\min\{1,\ 1+\min_i\alpha_i,\ 1+\min_j\beta_j\}$, case (i) follows from \cite[Theorem~4]{Tr91}.

\section*{Acknowledgements}

The author has been partially supported by MINECO/MICINN/FEDER grant no. PID2023-150727NB-I00, and
by the ``Mar\'{\i}a de Maeztu'' Excellence Unit IMAG, reference CEX2020-001105-M, funded by
MCINN/AEI/10.13039/501100011033/\allowbreak CEX2020-001105-M.

%=================================================================

\end{document}